\documentclass{amsart}

\usepackage{amssymb}
\usepackage{esint}
\usepackage{bbold}
\usepackage{xcolor}
\usepackage{enumerate}
\usepackage[backend=biber,style=alphabetic,maxnames=200,maxalphanames=6,giveninits]{biblatex}
\DeclareDelimFormat{finalnamedelim}{\addspace\bibstring{and}\space}
\usepackage[colorlinks=true]{hyperref}
\definecolor{hana}{RGB}{212,113,4}
\definecolor{better-black}{RGB}{77,77,82}
\definecolor{better-white}{RGB}{252,251,248}

\hypersetup{linkcolor=hana,urlcolor=hana,citecolor=hana}

\numberwithin{equation}{section}
\allowdisplaybreaks

\theoremstyle{plain}
\newtheorem{theorem}{Theorem}[section]
\newtheorem{lemma}[theorem]{Lemma}
\newtheorem{definition}[theorem]{Definition}
\newtheorem{remark}[theorem]{Remark}

\renewcommand{\d}{\partial}
\newcommand{\dd}{\,\mathrm{d}}
\newcommand{\tn}{\widetilde{\nabla}}

\newcommand{\R}{\mathbb{R}}
\newcommand{\N}{\mathbb{N}}
\newcommand{\hS}{\mathbb{S}}
\newcommand{\Do}{\R^{3}}
\newcommand{\G}{\R^{6}}

\newcommand{\cD}{\mathcal{D}}
\newcommand{\cH}{\mathcal{H}}
\newcommand{\COE}{C_{\mathrm{coe}}}

\title[The Cauchy Problem for the Wave Kinetic Landau Equation]{The Cauchy Problem for the Wave Kinetic Landau Equation}
\author[Z.~He]{Zihui He}

\address[Z.~He]
{Fakult\"at f\"ur Mathematik, Universit\"at Bielefeld, Postfach 100131, 33501 Bielefeld, Germany}
\email{zihui.he@uni-bielefeld.de}

\date{\today}

\begin{document}

\begin{abstract}
We study the three-dimensional spatially homogeneous wave kinetic Landau equation for Maxwellian potentials ($\gamma=0$) and hard potentials ($0<\gamma\le1$). This equation was formally derived in \cite{DH26} as the small-angle limit of the four-wave kinetic equation.

We prove local existence of weak solutions in a weighted $L^1\cap L^2$ framework. These solutions conserve mass, momentum and kinetic energy. Under additional regularity and moment assumptions, we establish uniqueness and stability in $L^2$.

We also formally derive the Coulomb wave kinetic Landau equation ($\gamma=-3$) from the Hartree equation by combining the large-box, weakly nonlinear limit with a small-angle limit.
\end{abstract}

\maketitle

\setcounter{tocdepth}{1}
\tableofcontents

\section{Introduction}

We study the following spatially homogeneous wave kinetic (WK) Landau equation
\begin{equation}
\label{landau}
\left\{
\begin{aligned}
&\d_t f=Q(f),\\
&Q(f)=\nabla_v\cdot\int_{\R^3}|v-v_*|^{2+\gamma}
    \Pi_{(v-v_*)^\perp}
    \big(f_*^2\nabla_v f-f^2\nabla_{v_*}f_*\big)
    \dd v_*.
\end{aligned}
\right.
\end{equation}
The unknown $f:[0,T]\times\R^{3}\to\R_+$ denotes the wave strength.
We write $f_*=f(t,v_*)$.
In this paper, we consider the Maxwellian and hard potential
cases $\gamma=0$ and $\gamma\in(0,1]$, respectively.
For $v\in\R^3$, $\Pi_{v^\perp}$ denotes the
orthogonal projection onto $v^\perp$ given by
\begin{align*}
    \Pi_{v^\perp}=\operatorname{I_3}-\frac{v\otimes v}{|v|^2}.
\end{align*}

\subsection{Related work}

Wave turbulence theory describes the statistical behaviour of weakly
nonlinear dispersive waves. A central question is how resonant
interactions transfer energy between Fourier modes and give rise to
cascades across scales. Wave kinetic equations describe the evolution
of the wave spectrum under these interactions. We refer to
\cite{zakharov2012kolmogorov} for background.

Consider the cubic nonlinear Schrödinger equation on the torus,
\begin{equation}
\label{NLS}
    i\partial_t u+\Delta u=|u|^2u,
    \qquad x\in\mathbb{T}^3:=(\mathbb{R}/\mathbb{Z})^3.
\end{equation}
Periodicity prevents waves from dispersing as they do on $\mathbb{R}^3$,
and interactions between Fourier modes can transfer energy across
scales. For the cubic equation on large periodic domains,
\textcite{DH23} tracked the mean squared amplitude of each Fourier mode
and derived the four-wave kinetic equation with constant interaction
amplitude in a joint large-box and weak-nonlinearity limit.

In three dimensions, the spatially homogeneous four-wave
kinetic equation with the collision
kernel $V$ can be written as
\begin{equation}
\label{WKE}
    \d_t f
    =\int_{\R^3\times\hS^2}
    V(v,v_*,v',v_*')
    \big(f'f_*'(f+f_*)-ff_*(f'+f_*')\big)
    \dd\sigma\,\dd v_*.
\end{equation}
Here $f=f(t,v)$, $f_*=f(t,v_*)$, $f'=f(t,v')$ and
$f_*'=f(t,v_*')$, where the outgoing wave vectors are parametrised by
\begin{align}
\label{para}
    v'=\frac{v+v_*}{2}+\frac{|v-v_*|}{2}\sigma,
    \quad
    v_*'=\frac{v+v_*}{2}-\frac{|v-v_*|}{2}\sigma,
    \qquad \sigma\in\hS^2.
\end{align}

For the spatially homogeneous four-wave kinetic equation
\eqref{WKE} with $V=1$, \textcite{GIT20}
proved local existence in weighted $L^2$ and $L^\infty$ spaces.
The isotropic case was studied in \cite{EV15}.
In the spatially inhomogeneous setting,  the global
existence of mild solutions for sufficiently small initial data was studied in \cite{Amp24}.

The WK Landau equation \eqref{landau} describes the cumulative effect
of small-angle interactions. A resonant interaction between an incoming
pair of wave vectors $(v,v_*)$ and an outgoing pair $(v',v_*')$ is
called grazing when the angle $\theta$ between $v-v_*$ and $v'-v_*'$
is small. Each such interaction changes the individual wave vectors
only slightly. To describe this regime, Duong and the author \cite{DH26}
considered a four-wave collision kernel of the form
\begin{equation*}
    V=|v-v_*|^\gamma b_\varepsilon(\theta),
\end{equation*}
where the angular weight concentrates near $\theta=0$ as
$\varepsilon\to0$. For sufficiently regular $f$, we
proved that the rescaled four-wave collision operator converges weakly
to the WK Landau operator $Q(f)$ in \eqref{landau}. 

In two-dimensional nonlinear optics, 
a semilocal model for the Schrödinger--Helmholtz equation
that takes the form of an isotropic WK Landau equation has been derived in \cite{SLN23}.

For the three-dimensional gravitational Hartree equation,
the authors of \cite{SN20} formally derived a four-wave kinetic equation in the
large-box limit under weak nonlinearity. Starting from the equivalent
Schrödinger--Poisson system, the authors of \cite{LPT18} derived the Coulomb WK
Landau collision operator, with $\gamma=-3$, by averaging weak
gravitational scattering to leading logarithmic order. In
Appendix~\ref{app}, we recover this operator by combining the four-wave
kinetic description in \cite{SN20} with an adaptation of the small-angle
argument in \cite{DH26}.

From an analytical perspective, the differential structure of the Landau collision operator makes it in some respects easier to analyse than the Boltzmann collision operator. A recent example is the study of the monotonicity of the Fisher information for the Landau equation \cite{GS25} and subsequently for the Boltzmann equation \cite{ISV26}. This provides a further motivation for studying the WK Landau equation. 

\subsection{Main results}
For any fixed $p \ge 1$, $s \ge 0$ and for any 
fixed function
$g: \Do \to \R$,
we denote
\begin{gather*}
    \|g\|_{L_s^p}:=\|\langle v\rangle^s g\|_{L^p(\R^3)},
    \quad
    \langle v\rangle:=\sqrt{1+|v|^2}.
\end{gather*}
The functional space $L_s^p(\R^3)$
consists of all functions satisfying
$\| g\|_{L^p_s}< \infty$.

For any fixed $T>0$, $q \ge 1$, $p \ge 1$, $k \ge 0$, $ s \ge 0$ and for any
fixed function
$f \colon [0,T] \times \Do \to \R$,
we denote
\begin{equation*}
    \|f \|_{L_t^q X_v}
    := \big\|
        \|f(t)\|_{X(\Do)}\big\|_{L^q([0,T])}
    \quad \text{with}\quad  X = H^k,\quad L^p \text{ or } L^p_s.
\end{equation*}
The functional space $L^q([0,T]; X(\Do))$
consists of all functions satisfying
$\| f\|_{L^q_t X_v}< \infty$.

\medskip 

We show the following main result.
\begin{theorem}
\label{main-thm}
Let $\gamma\in[0,1]$. Let
$f_0\in L^1_{s_2}\cap L^2_{s_1}$ be non-negative, where
\begin{align*}
    s_1>1\quad\text{and}\quad s_2=2
    &\qquad\text{if }\gamma=0,\\
    s_1\ge\gamma/2\quad\text{and}\quad s_2>2+\gamma
    &\qquad\text{if }\gamma\in(0,1].
\end{align*}
Then there exist $T>0$ and a non-negative weak solution $f\in L^\infty\big([0,T];L^1_{s_2}\cap L^2_{s_1}(\R^3)\big)$ (in the sense of Definition~\ref{def:weak-solution} below) of the
spatially homogeneous WK Landau equation \eqref{landau} on $[0,T]$
with initial datum $f_0$. Moreover, we have
\begin{gather*}
    \langle v\rangle^{s_1+\gamma/2}\nabla_v f\in L^2\big([0,T];L^2(\R^3)\big)\quad\text{and}
    \quad
    \langle v\rangle^{s_2+\gamma}f^2\in L^1\big([0,T];L^1(\R^3)\big).
\end{gather*}
For every $t\in[0,T]$, we have the following mass, momentum and energy conservation laws
\begin{gather*}
    \int_{\Do}(1,v,|v|^2)f_t(v)\dd v =
   \int_{\Do}(1,v,|v|^2)f_0(v)\dd v.
\end{gather*}

\begin{itemize}
\item \underline{\it Maxwellian case.}
    If $f_0\in L^6(\Do)$, then $f\in L^\infty_tL^6_v$.
If $f_0\in L^2_2$, then we have $f\in L^\infty_tL^2_2$ and
$\langle v\rangle^2\nabla_v f\in L^2_tL^2_v$.
Let $f_1$ and $f_2$ be two weak solutions satisfying the above
energy bounds and conservation laws, whose initial data have the same
mass and momentum. If
    $f_i\in L^\infty_tL^2_2$ for $i=1,2$,
    $f_2\in L^\infty_tL^6_v$, and
    $\langle v\rangle^2\nabla_v f_2\in L^2_tL^2_v$, then we have
    \begin{align*}
        \|f_1-f_2\|_{L^\infty_tL^2_v}
        \lesssim \|f_1(0)-f_2(0)\|_{L^2_v}.
    \end{align*}

    \item \underline{\it Hard potential case.}
    If $\langle v\rangle^{2+\gamma}f_0\in H^1_v$, then
    the local weighted $H^1_v$ estimate holds on a possibly
    shorter interval $[0,T']$, with $0<T'\le T$, on which we have
    \begin{align*}
        \langle v\rangle^{2+\gamma}f\in L^\infty_tH^1_v\quad\text{and}
        \quad
        \langle v\rangle^{2+3\gamma/2}\nabla_v f\in L^2_tH^1_v.
    \end{align*}
    If in addition $\langle v\rangle^{12+2\gamma}f_0\in L^2_v$,
    then, after decreasing $T'$ if necessary, we have
    $\langle v\rangle^{12+2\gamma}f\in L^\infty_tL^2_v$.

    Let $f_1$ and $f_2$ be two weak solutions on $[0,T']$.
    If $f_i\in L^\infty_tH^1_v\cap L^2_tH^2_v$ and
    $\langle v\rangle^{12+2\gamma}f_i\in L^\infty_tL^2_v$
    for $i=1,2$, then we have
    \begin{align*}
        \|f_1-f_2\|_{L^\infty_tL^2_v}
        \lesssim \|f_1(0)-f_2(0)\|_{L^2_v}^{1/2}.
    \end{align*}
\end{itemize}
\end{theorem}

The WK Landau equation \eqref{landau} has a similar form as the classical Landau equation, which is obtained by replacing
$f_*^2\nabla_v f-f^2\nabla_{v_*}f_*$ by
$f_*\nabla_v f-f\nabla_{v_*}f_*$ in \eqref{landau}.  Global-in-time existence, uniqueness and regularity for the spatially homogeneous classical Landau equation were studied in \cite{Vil98} for Maxwellian molecules and in \cite{DV00a} for hard potentials. In the classical case, conservation of mass and energy and an upper bound on the Boltzmann entropy give a uniform coercivity estimate for $\bar a[f]:=|\cdot|^{2+\gamma}\Pi_{\cdot^\perp}*_v f$. In the WK Landau equation \eqref{landau}, the diffusion coefficient is $\bar a[f^2]$. To estimate it from below, we use an $L^2_v$ bound on $f$ in place of the entropy bound. The resulting lower bound for the coercivity constant therefore depends on $\|f\|_{L^2}$. The main analytical difficulty is thus to close the $L^2$ energy estimate when the coercivity constant itself depends on the $L^2$ norm of the solution.

\medskip

{\bf Proof strategy:}
\begin{itemize}
    \item In Section \ref{sec:pre}, we define weak solutions and derive the coercivity lower bound explicitly in terms of the mass, energy and $L^2_v$ norm of $f$.

    \item In Section \ref{sec:app}, we regularise the collision kernel
and add a diffusion term to obtain a uniformly parabolic approximation
with parameter $n\in\N_+$. By a fixed-point argument, we construct local
solutions $f_n$ on a time interval that may depend on $n$.

\item In Sections \ref{sec:Max} and \ref{sec:hard}, we then prove Theorem \ref{main-thm} for the Maxwellian and hard potential cases, respectively. In both cases, we use the lower bound for the coercivity constant in the $L^2_v$ energy estimate for $f_n$ to obtain a closed differential inequality for $\|f_n\|_{L^2_v}^2$. We then obtain a uniform $L^2_v$ bound on a time interval $[0,T]$ independent of $n$. It follows that the coercivity constant has a positive uniform lower bound. We use this bound to derive the regularity estimates needed to pass to the limit. A continuation argument allows us to extend the approximate solutions to $[0,T]$. We also show uniqueness and stability for weak solutions satisfying the regularity and moment bounds in Theorem \ref{main-thm}.
\end{itemize}

\subsection*{AI tools} All theorems and proofs were originally developed by the author. The author used ChatGPT to polish the language, check individual steps in the proofs, and identify related work in the physics literature, including \cite{LPT18,SN20,SLN23}.

\subsection*{Acknowledgement}  Funded by the Deutsche Forschungsgemeinschaft (DFG, German Research Foundation) – Project-ID 317210226 – SFB 1283.

The author is grateful to Hong Duong, Matthias Erbar and Sebastian Herr for the helpful discussions and comments.

\section{Preliminaries}
\label{sec:pre}

We summarise the basic formal properties of the WK Landau equations in Section \ref{subsec:prop}. We define weak solutions in Section \ref{subsec:weak-sol}. We show the coercivity of the diffusion coefficient in Section \ref{subsec:coe}.

Throughout this paper, we write $B^R$ for the ball in $\R^3$ centred at $0$ with radius $R>0$. We take $\chi=\chi(r)$ to be a smooth,
non-increasing cutoff function on $\R_+$ satisfying
$\chi(r)=1$ for $0\le r\le1$ and $\chi(r)=0$ for $r\ge2$.

\subsection{Formal properties}\label{subsec:prop}

The equation \eqref{landau} is invariant under the scaling
\begin{equation*}
    \label{scaling}
    f(t,v)\mapsto \lambda^{(3+\gamma)/2}f(t,\lambda v),
    \qquad \lambda>0.
\end{equation*}

The equation admits the formal stationary profiles
\begin{align*}
   f(v)=\frac{1}{\alpha+\beta\cdot v+\gamma|v|^2},
    \qquad (\alpha,\beta,\gamma)\in\R\times\R^3\times\R,
\end{align*}
where $\alpha+\beta\cdot v+\gamma|v|^2>0$ for all $v\in\R^3$.

We summarise some formal properties of WK Landau in \cite{DH26}.
For any smooth function $\phi=\phi(v)$, we define the Landau gradient
\begin{align*}
    \widetilde\nabla\phi
    =|v-v_*|\Pi_{(v-v_*)^\perp}
    \big(\nabla_v\phi-\nabla_{v_*}\phi_*\big).
\end{align*}
We denote by $\tn\cdot$ the adjoint of $\tn$ given by
\begin{equation*}
    \widetilde\nabla\cdot \Psi=\nabla_v\cdot \int_{\Do}|v-v_*|\Pi_{(v-v_*)^\perp} (\Psi-\Psi_*)\dd v_*,\quad \Psi:\G\to\R^3.
\end{equation*}
The choice of the Landau gradient is not unique; we refer to \cite{DuongHe2025,DH26b} for more discussion. We can then write \eqref{landau} in the form
of a continuity equation with quadratic mobility $(ff_*)^2$
\begin{align*}
    \d_t f=-\frac12\widetilde\nabla\cdot
    \big(B(ff_*)^2\widetilde\nabla f^{-1}\big).
\end{align*}
Since $\tn(1,v,|v|^2)=0$, we
formally have the conservation laws
\begin{equation*}
    \int_{\Do}(1,v,|v|^2)f_t\dd v
    =\int_{\Do}(1,v,|v|^2)f_0\dd v,
    \quad t\in[0,T].
\end{equation*}
We define the wave entropy formally by
\begin{align*}
    \cH(f)=\int_{\Do}\log f\dd v.
\end{align*}
On a formal level, the wave entropy is
non-decreasing
\begin{gather*}
   \frac{\dd}{\dd_t}\cH(f)=
    \frac12\int_{\G}
    |v-v_*|^\gamma(ff_*)^2|\tn f^{-1}|^2\dd v_*\dd v\ge0.
\end{gather*}
The formal gradient flow structures of the wave kinetic and WK Landau equations in the spatially homogeneous case and their GENERIC (General Equation for Non-Equilibrium Reversible--Irreversible Coupling) structures in the spatially inhomogeneous case were discussed in \cite{DH26,DH26C}. For the classical spatially inhomogeneous Boltzmann and Landau equations, we refer to \cite{Oett05,DuongHe2025} for formal treatments of the corresponding structures. For rigorous treatments of these structures in the fuzzy variants, where collisions are spatially delocalised, see \cite{EH25,DuongHe2025,DH25b,DGH25}.

\subsection{Weak solutions}
\label{subsec:weak-sol}

We define the kernel $A(|v-v_*|):=|v-v_*|^{2+\gamma}$ with $\gamma\in[0,1]$. For $v,v_*\in \R^3$, we define 
\begin{align*}
    a(v-v_*)&=|v-v_*|^{2+\gamma}\Pi_{(v-v_*)^\perp},\\
    b(v-v_*)&=\nabla_v\cdot a
    =-2|v-v_*|^\gamma(v-v_*),\\
    c(v-v_*)&=\nabla_v\cdot b
    =-2(3+\gamma)|v-v_*|^\gamma.
\end{align*}
We note that  $|a|\lesssim|v-v_*|^{2+\gamma}$,
$|b|\lesssim|v-v_*|^{1+\gamma}$, and
$|c|\lesssim|v-v_*|^\gamma$.

For their convolutions with $f$, we write
\begin{gather*}
    \bar a=\bar a[f]:=a*_vf,\quad
    \bar b=\bar b[f]:=b*_vf,\quad
    \bar c=\bar c[f]:=c*_vf.
\end{gather*}
By integration by parts in $v_*$, we have
\begin{align*}
    Q(f)
    &=
    \nabla_v\cdot
    \bigl(\bar a[f^2]\nabla_v f-\bar b[f]f^2\bigr).
\end{align*}

Based on this formulation, we define the weak solution in the following way.
\begin{definition}
\label{def:weak-solution}
Let $f_0\in L^1_2\cap L^2(\R^3;\R_+)$. We say that a non-negative
function
$f\in C([0,T];\cD'(\R^3))\cap L^\infty([0,T];L^1_{2+\gamma}(\R^3))\cap L^2([0,T]; L^2_{1+\gamma/2}(\R^3))$
is a weak solution of the WK Landau equation \eqref{landau} with initial datum $f_0$
if
\begin{align*}
    &-\int_{\Do}\varphi_0f_0\dd v
    -\int_0^T\int_{\Do}\d_t\varphi f\dd v\dd t\\
    =&{}\int_0^T\int_{\R^6}
    \big(\nabla_v^2\varphi:a
    +(\nabla_v\varphi-\nabla_{v_*}\varphi_*)\cdot b\big)
    ff_*^2\dd v_*\dd v\dd t.
\end{align*}
for all $\varphi\in C^\infty_c([0,T)\times\R^3)$.
\end{definition}

\subsection{Coercivity}\label{subsec:coe}

In this subsection, we follow \cite{ALL15} to show the following coercivity lemma for $\overline a[f^2]$.
\begin{lemma}
\label{lem:coer}
Let $f\in L^1_2\cap L^2(\Do;\R_+)$ be non-trivial. Then we have the coercivity estimate
\begin{equation}
\label{coe-2}
    \xi^T\overline a[f^2](v)\xi
    \ge \COE\langle v\rangle^\gamma|\xi|^2
    \qquad\forall v,\xi\in \Do,
\end{equation}
where
\begin{align}
\label{coe}
    \COE\ge C_0\|f\|_{L^1}^2
    \min\left\{1,\frac{\|f\|_{L^1}^2}{8\|f\|_{L^2}^2}\right\}>0
\end{align}
and $C_0>0$ depends only on $\gamma$ and $\|f\|_{L^1_2}/\|f\|_{L^1}$.
\end{lemma}

\begin{proof}
We set $M_0=\|f\|_{L^1}$. We take $L=(2\|f\|_{L^1_2}/\|f\|_{L^1})^{1/2}$ such that
\begin{align*}
    \int_{B^L_v} f\dd v
    &\ge M_0-L^{-2}\int_{(B^L_v)^c} |v|^2f\dd v \ge  M_0/2.
\end{align*}

For $\xi\ne0$, we write $\hat\xi=\xi/|\xi|$. For
$\theta\in(0,1)$, we define the cone centred at $v$ by
\begin{align*}
    \Omega_{\theta,\hat\xi,v}
    :=
    \left\{v_*\in\R^3\setminus\{v\}
    \,\middle|\,
    \Big|\frac{v-v_*}{|v-v_*|}\cdot\hat\xi\Big|
    \ge\cos\theta
    \right\}.
\end{align*}
On the one hand, we have
\begin{align*}
    \big|B^L_{v_*}\cap\Omega_{\theta,\hat\xi,v}\big|
    \le C L(L+|v|)^2\tan^2\theta.
\end{align*}
Indeed, the projection of $B^L_{v_*}$ onto the cone axis has
length at most $2L$, and each cross-section of the intersection
is contained in a ball of radius $(L+|v|)\tan\theta$.

On the other hand, for $v_*\in\Omega_{\theta,\hat\xi,v}^c$
with $v_*\ne v$, we have
\begin{align*}
    \xi^Ta(v-v_*)\xi
    &=
    A(|v-v_*|)
    \Big(1-\frac{|(v-v_*)\cdot\hat\xi|^2}{|v-v_*|^2}\Big)
    |\xi|^2\\
    &\ge A(|v-v_*|)\sin^2\theta\,|\xi|^2.
\end{align*}

We next bound the mass of $f^2$ remaining after removing a set of
small measure. We choose
\begin{align*}
    \delta=\min\left\{
        \frac14,\frac{M_0^2}{32\|f\|_{L^2_v}^2}
    \right\}.
\end{align*}
For any measurable set $E\subset B^L_{v_*}$ with $|E|\le2\delta$,
we have
\begin{align*}
    \int_E f\dd v_*
    \le |E|^{1/2}\|f\|_{L^2_v}
    \le (2\delta)^{1/2}\|f\|_{L^2_v}
    \le \frac{M_0}{4}.
\end{align*}
It follows that
\begin{align*}
    \int_{B^L_{v_*}\setminus E}f\dd v_*
    \ge \frac{M_0}{2}-\frac{M_0}{4}
    =\frac{M_0}{4}.
\end{align*}
Thus, by the Cauchy--Schwarz inequality, we have
\begin{align*}
    \int_{B^L_{v_*}\setminus E}f^2\dd v_*
    &\ge \frac{1}{|B^L|}
        \Big(\int_{B^L_{v_*}\setminus E}f\dd v_*\Big)^2
    \ge \frac{M_0^2}{16|B^L|}.
\end{align*}

We then choose $\theta$ such that
\begin{equation}
\label{tan}
    \tan\theta
    =\min\left\{
        \frac12,\,
        \Big(\frac{\delta}
        {CL(L+|v|)^2}\Big)^{\frac12}
        \right\},
\end{equation}
which ensures that $|B^L_{v_*}\cap\Omega_{\theta,\hat\xi,v}|\le\delta$.
By \eqref{tan} and $\sin^2\theta=\tan^2\theta/(1+\tan^2\theta)$,
we also have
\begin{align*}
    \sin^2\theta
    \gtrsim_{L}
    \delta \langle v\rangle^{-2}.
\end{align*}

\smallskip

We split into the cases $|v|>2L$ and $|v|\le2L$.

\begin{itemize}
    \item {\bf The case of $|v|>2L$.}
    Taking $E=B^L_{v_*}\cap\Omega_{\theta,\hat\xi,v}$, we obtain
    \begin{equation}
    \label{mass-1}
        \int_{B^L_{v_*}\cap\Omega_{\theta,\hat\xi,v}^c}
        f^2(v_*)\dd v_*
        \ge \frac{M_0^2}{16|B^L|}.
    \end{equation}
    Since $|v_*|\le L$, we have
    \begin{align*}
        \frac{|v|}{2}\le |v-v_*|\le\frac{3|v|}{2}.
    \end{align*}
    It follows that $A(|v-v_*|)\gtrsim\langle v\rangle^{2+\gamma}$.
    Combining this with \eqref{mass-1} and the angular bound,
    we obtain
    \begin{align*}
        \xi^T\overline a[f^2](v)\xi
        \gtrsim_L
        \frac{M_0^2}{|B^L|}\delta
        \langle v\rangle^\gamma|\xi|^2.
    \end{align*}

    \smallskip

    \item {\bf The case of $|v|\le2L$.}
    Let $E$ be the intersection of $B^L_{v_*}$ with the cylinder
    of radius $(L+|v|)\tan\theta$ about the cone axis.
    By the same cross-section estimate and \eqref{tan}, we have
    $|E|\le\delta$. Since $|v-v_*|\le3L$ on $B^L_{v_*}$ and
    $\gamma\in[0,1]$, we have
    \begin{align*}
        \int_{B^L_{v_*}}|v-v_*|^{-\gamma}\dd v_*
        \le \frac{4\pi(3L)^{3-\gamma}}{3-\gamma}
        \lesssim |B^L|.
    \end{align*}
    Thus, by the Cauchy--Schwarz inequality, we obtain
    \begin{equation}
    \label{mass-2}
        \int_{B^L_{v_*}\setminus E}|v-v_*|^\gamma f^2(v_*)\dd v_*
        \ge
        \frac{\Big(\int_{B^L_{v_*}\setminus E}f\dd v_*\Big)^2}
        {\int_{B^L_{v_*}}|v-v_*|^{-\gamma}\dd v_*}
        \gtrsim \frac{M_0^2}{|B^L|}.
    \end{equation}
    On $B^L_{v_*}\setminus E$, the squared distance to the cone axis
    satisfies
    \begin{equation}
    \label{tan-2}
        |v-v_*|^2-|(v-v_*)\cdot\hat\xi|^2
        \ge (L+|v|)^2\tan^2\theta
        \gtrsim_L\delta,
    \end{equation}
    where the last inequality follows from \eqref{tan}.
    Since $A(r)=r^{2+\gamma}$, combining \eqref{mass-2} and
    \eqref{tan-2} gives
    \begin{align*}
        \xi^T\overline a[f^2](v)\xi
        \gtrsim_L
        \frac{M_0^2}{|B^L|}\delta |\xi|^2.
    \end{align*}
    Since $\langle v\rangle^\gamma$ is bounded above on
    $\{|v|\le2L\}$, this gives the desired bound in this case.
\end{itemize}

Combining the two cases and using
$\delta=\frac14\min\{1,M_0^2/(8\|f\|_{L^2_v}^2)\}$,
we obtain \eqref{coe-2} with the stated dependence of
$\COE$. The case $\xi=0$ is immediate.
\end{proof}

\section{Diffusive approximation}
\label{sec:app}

We consider the following diffusive approximation
\begin{equation}
\label{app-1}
    \begin{aligned}
        \d_t f
        =Q^n(f)
        +\bigl(n^{-1}+\langle v\rangle^\gamma\lambda_n \bigr)
        \Delta_v f-\Delta_v\bigl(\langle v\rangle^\gamma\lambda_n \bigr)f,
    \end{aligned}
\end{equation}
where $Q^n$ corresponds to the approximate kernel $A_n$ defined below.
We choose a smooth, non-negative, nondecreasing function $\lambda$
such that
\begin{align*}
    \lambda(r)=0\quad\text{for }r\le\frac14,
    \qquad
    \lambda(r)=1\quad\text{for }r\ge\frac12.
\end{align*}
We take $\lambda_n(v)=\lambda(|v|/n)$.
The additional terms preserve the divergence form, since
\begin{align*}
    &\bigl(n^{-1}+\langle v\rangle^\gamma\lambda_n \bigr)
    \Delta_v f
    -\Delta_v\bigl(\langle v\rangle^\gamma\lambda_n \bigr)f\\
    =&{}\nabla_v\cdot\Bigl(
    \bigl(n^{-1}+\langle v\rangle^\gamma\lambda_n \bigr)
    \nabla_v f
    -f\nabla_v\bigl(\langle v\rangle^\gamma\lambda_n \bigr)
    \Bigr).
\end{align*}
The additional $\lambda_n$ terms are inspired by the treatment of
the classical Landau equation in \cite{DV01}. We use these terms to obtain
the uniform coercivity estimate \eqref{coe-app} for the diffusion term.

Let $\{G_n\}$ denote the sequence of normalized Gaussian mollifiers
\begin{align*}
    G_n(v)=\Big(\frac{n}{2\pi}\Big)^{3/2}
    \exp\Big(-\frac{n|v|^2}{2}\Big),
    \qquad v\in\R^3,\quad n\in\N_+.
\end{align*}
For non-negative $f_0\in L^1_2\cap L^2(\Do)$ of positive mass,
we take the approximate initial datum
\begin{align}
\label{f:n-0}
    \tilde f_{n,0}
    =\exp(-|v|^2/n)\big(f_0*_vG_n\big),
    \quad
    f_{n,0}
    =\frac{\|f_0\|_{L^1}}{\|\tilde f_{n,0}\|_{L^1}}\tilde f_{n,0},
\end{align}
which preserves the $L^1$-norm.

For the kernel $A(r)=r^{2+\gamma}$ with $\gamma\in[0,1]$, we take
\begin{align*}
    A_n(r)
    =r^2(r^2+n^{-2})^{\gamma/2}\exp(-r^2/n^2).
\end{align*}
The associated kernels $a_n$, $b_n=\nabla_z\cdot a_n$ and
$c_n=\nabla_z\cdot b_n$ are smooth and rapidly decreasing.
Moreover, we have $A_n(r)\to A(r)$ as $n\to\infty$ and
\begin{align*}
    A_n(r)\ge e^{-1}r^{2+\gamma},
    \qquad 0\le r\le n.
\end{align*}

We show the following lemma.
\begin{lemma}
    \label{lem:app-ext}
    Let $n\in\N_+$ be fixed.
    For $T_n>0$ sufficiently small, there exists a unique weak
    solution $f_n$ to \eqref{app-1} in the class $\mathcal K_{T_n,R}^n$
    defined below, with initial datum $f_{n,0}$ given by \eqref{f:n-0}.

    We have the following mass, momentum and energy equalities,
    for every $t\in[0,T_n]$,
    \begin{equation}
        \label{cl:energy-app}
        \begin{aligned}
            \int_v f_n(t,v)\dd v
            &=\int_v f_0\dd v,\\
            \int_v vf_n(t,v)\dd v
            &=\int_v vf_{n,0}\dd v
            +2\int_0^t\int_v
            \nabla_v\bigl(\langle v\rangle^\gamma\lambda_n \bigr)
            f_n\dd v\dd s,\\
            \int_v|v|^2f_n(t,v)\dd v
            &=\int_v|v|^2f_{n,0}\dd v
            +6 n^{-1}t\|f_0\|_{L^1}\\
            &\quad+\int_0^t\int_v
            \Bigl(
            6\langle v\rangle^\gamma\lambda_n
            +4v\cdot\nabla_v
            \bigl(\langle v\rangle^\gamma\lambda_n \bigr)
            \Bigr)f_n\dd v\dd s.
        \end{aligned}
    \end{equation}

    Moreover, we have, for all $t\in[0,T_n]$,
    \begin{equation}
        \label{coe-app}
        \begin{aligned}
        &\xi^T\Bigl(
        \bar a_n[f_n^2]
        +\bigl(n^{-1}+\langle v\rangle^\gamma\lambda_n \bigr)\operatorname{I_3}
        \Bigr)\xi\ge 
        C_{\mathrm{coe},n}(t)\langle v\rangle^\gamma|\xi|^2
        \quad\forall  v,\,\xi\in\Do,
    \end{aligned}
    \end{equation}
    where \begin{align*}
    C_{\mathrm{coe},n}(t)
    =\min\left\{
        1,\,
        C_{0,n}\|f_0\|_{L^1}^2
        \min\left\{
            1,\frac{\|f_0\|_{L^1}^2}
            {8\|f_n\|_{L^2}^2}
        \right\}
    \right\}>0,
\end{align*}
where $C_{0,n}>0$ depends only on $\gamma$ and $\|f_n\|_{L^1_2}/\|f_0\|_{L^1}$.

\end{lemma}

\begin{proof}
Let $n\in\N_+$ be fixed.
For notational convenience, we write $f_0$ for $f_{n,0}$
during the fixed-point argument.
We fix $R>0$ such that $\|f_0\|_{H^2(\Do)}\le 2R$. We note that $\|f_{n,0}\|_{H^2(\Do)}\le R/2$.

We define
\begin{equation*}
\begin{aligned}
  \mathcal K_{T_n,R}^n
    :=
    \left\{
    g\in C([0,T_n];L^2(\Do))\cap L^\infty(0,T_n;H^2(\Do))
    \,\middle|\,
    \begin{aligned}
        &g(0)=f_{n,0},\\
        &\|g\|_{L^\infty(0,T_n;H^2(\Do))}\le R,\\
        &0\le g(t,v)\le
        C_0'\exp(-C_0\langle v\rangle)
    \end{aligned}
    \right\}.    
\end{aligned}
\end{equation*}
We choose $C_0',C_0>0$ such that
$f_0(v)\le \frac12 C_0'\exp(-2C_0\langle v\rangle)$.

We equip $\mathcal K_{T_n,R}^n$ with the metric
\begin{align*}
    d(g,f)
    =\sup_{0\le t\le T_n}
    \|g(t)-f(t)\|_{L^2_v}.
\end{align*}
The metric space is complete, since the uniform $H^2$ bound is preserved
under convergence in $C([0,T_n];L^2)$ by weak lower semicontinuity,
and the pointwise exponential bound passes to the limit.

We define the map $\Phi_n(g)=u$ by solving the linear equation
\begin{equation}
\label{app-2}
    \begin{aligned}
        \d_tu
        ={}&\bigl(n^{-1}+\langle v\rangle^\gamma\lambda_n \bigr)
        \Delta_vu+\bar a_n[g^2]:\nabla_v^2u\\
        &+\bigl(\bar b_n[g^2]-2g\bar b_n[g]\bigr)\cdot\nabla_vu\\
        &-\Bigl(\bar c_n[g]g
        +\Delta_v\bigl(\langle v\rangle^\gamma\lambda_n \bigr)
        \Bigr)u,
        \qquad u|_{t=0}=f_{n,0}.
    \end{aligned}
\end{equation}
The diffusion matrix is bounded below by $n^{-1}\operatorname{I_3}$.
For fixed $n$, the coefficient
$n^{-1}+\langle v\rangle^\gamma\lambda_n$ is comparable to
$\langle v\rangle^\gamma$. 
By standard variational theory for parabolic equations
(see, for example, \cite{Lio61}), we obtain a unique weak solution
$u\in C([0,T];L^2(\Do))$ with
$\langle v\rangle^{\gamma/2}\nabla_v u\in L^2([0,T];L^2(\Do))$.

We show additional regularity.
We have the following coefficient bounds
\begin{align}
\label{useful-1}
    \|\bar a_n[g^2]\|_{W^{2,\infty}}
    +\|\bar b_n[g^2]\|_{W^{2,\infty}}
    &\lesssim_n\|g\|_{L^2}^2,
    \notag\\
    \|\bar b_n[g]\|_{W^{2,\infty}}
    +\|\bar c_n[g]\|_{W^{2,\infty}}
    &\lesssim_n\|g\|_{L^2}.
\end{align}
The artificial diffusion coefficients have the following uniformly in $n$ pointwise bound
\begin{align}
\label{useful-2}
    0\le\langle v\rangle^\gamma\lambda_n
    \le\langle v\rangle^\gamma,\quad 
    \big|\nabla_v^j
    \bigl(\langle v\rangle^\gamma\lambda_n \bigr)\big|
    \lesssim_j\langle v\rangle^{\gamma-j},
    \qquad 1\le j\le4.
\end{align}
Indeed, the positive-order derivatives of $\lambda_n$
are supported on $\{n/4\le |v|\le n/2\}$, where
$|\nabla_v^j\lambda_n|\lesssim_j n^{-j}$.

To apply the fixed-point argument, we show that
\begin{align}
\label{goal:app-1}
    \Phi_n(\mathcal K_{T_n,R}^n)\subseteq\mathcal K_{T_n,R}^n,
    \qquad
    d\bigl(\Phi_n(g),\Phi_n(f)\bigr)
    \le C\sqrt{T_n}\,d(g,f).
\end{align}
The constants below may depend on $R,n,C_0',C_0$,
the fixed kernel and the initial datum, but not on
$g\in\mathcal K_{T_n,R}^n$.

\begin{itemize}

\item \underline{\it $L^2$-estimate.}
We test \eqref{app-2} by $u$.
Since $\nabla_v\cdot\bar a_n[g^2]=\bar b_n[g^2]$, we have
\begin{align*}
    &\int_v u\bigl(\bar a_n[g^2]:\nabla_v^2u
    +\bar b_n[g^2]\cdot\nabla_vu\bigr)\dd v\\
    =&{}-\int_v(\nabla_vu)^T\bar a_n[g^2]\nabla_vu\dd v
    \le0.
\end{align*}
For the additional diffusion terms, integration by parts gives
\begin{align*}
    &\int_v u\Bigl(
    \langle v\rangle^\gamma\lambda_n \Delta_vu
    -\Delta_v\bigl(\langle v\rangle^\gamma\lambda_n \bigr)u
    \Bigr)\dd v\\
    =&{}-\int_v
    \langle v\rangle^\gamma\lambda_n |\nabla_vu|^2\dd v
    -\frac12\int_v
    \Delta_v\bigl(\langle v\rangle^\gamma\lambda_n \bigr)
    u^2\dd v\\
    \le&{} C\|u\|_{L^2}^2,
\end{align*}
where we always take $C>0$ independent of $n$ in this proof.

By Sobolev embedding $H^2(\Do)\hookrightarrow L^\infty(\Do)$, we have
\begin{align*}
    &\Big|\int_v u\bigl(
    2g\bar b_n[g]\cdot\nabla_vu
    +\bar c_n[g]gu\bigr)\dd v\Big|\\
   \lesssim&{}_n
    R^2\|u\|_{L^2}
    \bigl(\|u\|_{L^2}+\|\nabla_vu\|_{L^2}\bigr)\\
    \le&{} \delta\|\nabla_vu\|_{L^2}^2
    +C_n\|u\|_{L^2}^2.
\end{align*}
We choose  $0<\delta\le(2n)^{-1}$,
we obtain, for every $t\in[0,T_n]$,
\begin{align*}
    \|u(t)\|_{L^2}^2
    +n^{-1}\int_0^t\|\nabla_vu(s)\|_{L^2}^2\dd  s
    \le
    \|f_0\|_{L^2}^2+C\int_0^t\|u(s)\|_{L^2}^2\dd  s.
\end{align*}
Grönwall's inequality gives
\begin{align*}
    \|u(t)\|_{L^2}^2
    +n^{-1}\int_0^t\|\nabla_vu(s)\|_{L^2}^2\dd  s
    \le e^{Ct}\|f_0\|_{L^2}^2.
\end{align*}

More generally, testing \eqref{app-2} by $\langle v\rangle^{2s}u$, we have
\begin{align*}
    &\|\langle v\rangle^su(t)\|_{L^2}^2
    +n^{-1}\int_0^t
    \|\langle v\rangle^s\nabla_vu\|_{L^2}^2
    \le e^{C_nt}\|\langle v\rangle^sf_0\|_{L^2}^2.
\end{align*}

\item \underline{\it $H^k$-estimate.}
We test \eqref{app-2} by $(-\Delta_v)^ku$ for $k=1,2$.
The constant artificial diffusion gives
\begin{align*}
    n^{-1}\int_v(-\Delta_v)^ku\,\Delta_vu\dd  v
    =-n^{-1}
    \|\nabla_v(-\Delta_v)^{k/2}u\|_{L^2}^2.
\end{align*}
Concerning the remaining diffusion terms, the principal parts are non-positive.
By \eqref{useful-1} and \eqref{useful-2}, the commutator terms
are bounded by
\begin{align*}
    \delta\|\nabla_vu\|_{H^2}^2+C_{n,\delta}\|u\|_{H^2}^2.
\end{align*}
For the lower-order terms, the Sobolev
embeddings $H^2(\R^3)\hookrightarrow L^\infty(\R^3)$ and
$H^1(\R^3)\hookrightarrow L^p(\R^3)$ for $2\le p\le6$ ensure that
\begin{align}
\label{key}
    \|g\bar b_n[g]\cdot\nabla_vu\|_{H^1}
    +\|g\bar c_n[g]u\|_{H^1}\lesssim_n R^2\|u\|_{H^2}.
\end{align}
The correction $\lambda_n$ terms are bounded by, up to a constant, $\|u\|_{H^2}$ as  a consequence of \eqref{useful-2}.

Combining the estimates for $k=0,1,2$
and choosing $\delta$ sufficiently small, we have 
\begin{align*}
    \|u(t)\|_{H^2}^2
    +n^{-1}\int_0^t\|\nabla_vu(s)\|_{H^2}^2\dd  s
    \le
    \|f_0\|_{H^2}^2
    +C\int_0^t\|u(s)\|_{H^2}^2\dd s.
\end{align*}
Grönwall's inequality implies
\begin{align*}
    \|u(t)\|_{H^2}^2
    +n^{-1}\int_0^t\|\nabla_vu(s)\|_{H^2}^2\dd  s
    \le e^{Ct}\|f_0\|_{H^2}^2.
\end{align*}
We choose $T_n$ small enough such that
$e^{CT_n}\|f_0\|_{H^2}^2\le R^2$.

\item \underline{\it Continuity in time.}
By integration by parts, for every $s\ge0$, we have 
\begin{align*}
    \|\langle v\rangle^s\nabla_vu\|_{L^2}^2
    \lesssim_s
    \|\langle v\rangle^{2s}u\|_{L^2}\|u\|_{H^2}
    +\|\langle v\rangle^su\|_{L^2}^2.
\end{align*}
We write the equation \eqref{app-2} in divergence form
\begin{align*}
        \d_tu
        ={}&\nabla_v\cdot \Big(\big(n^{-1}+\langle v\rangle^\gamma\lambda_n+\bar a_n[g^2]\big)\nabla u-2g\bar b_n[g] u\Big)\\
        &+\big(\bar c_n[g]g-\nabla g\cdot\bar b_n[g]\big) u-u\nabla(\langle v\rangle^\gamma\lambda_n),
    \end{align*}
we have 
\begin{align*}
    \|\d_tu\|_{H^{-1}}\le C.
\end{align*}
Interpolation between $H^{-1}$ and $H^1$ then gives
\begin{align*}
    \|u(t)-u(s)\|_{L^2}^2\le C|t-s|.
\end{align*}
Hence, we have  $u\in C([0,T_n];L^2(\Do))$.

\item \underline{\it Exponential bound.}
The coefficients $\bar a_n[g^2]$,
$\bar b_n[g^2]-2g\bar b_n[g]$, and $\bar c_n[g]g$ are bounded
uniformly over $g\in\mathcal K_{T_n,R}^n$.
Since $\langle v\rangle^\gamma\le\langle v\rangle$,
a direct computation shows that
\begin{align*}
    \frac12 C_0'e^{C_nt}
    \exp\Big(-\frac{2C_0\langle v\rangle}{1+C_nt}\Big)
\end{align*}
is a supersolution of \eqref{app-2} for $C_n$ sufficiently large.
The comparison principle therefore gives
\begin{align*}
    0\le u(t,v)
    &\le\frac12 C_0'e^{C_nt}
    \exp\Big(-\frac{2C_0\langle v\rangle}{1+C_nt}\Big)\\
    &\le C_0'\exp(-C_0\langle v\rangle)
\end{align*}
for $T_n$ sufficiently small.

This completes the proof that
$\Phi_n(\mathcal K_{T_n,R}^n)\subseteq\mathcal K_{T_n,R}^n$.

\item \underline{\it Contraction estimate.}
Let $u_i=\Phi_n(g_i)$ for $i=1,2$, and write $\bar u=u_1-u_2$.
Then $\bar u$ satisfies
\begin{equation*}
\label{app-diff}
\begin{aligned}
    \d_t\bar u
    ={}&\nabla_v\cdot\Bigl(
    \Bigl[\bar a_n[g_1^2]
    +\bigl(n^{-1}+\langle v\rangle^\gamma\lambda_n \bigr)\operatorname{I_3}
    \Bigr]\nabla_v\bar u\\
    &\qquad\qquad-\bar u
    \nabla_v\bigl(\langle v\rangle^\gamma\lambda_n \bigr)
    \Bigr)\\
    &-2g_1\bar b_n[g_1]\cdot\nabla_v\bar u
    -\bar c_n[g_1]g_1\bar u\\
    &+\nabla_v\cdot\Bigl(
    \bigl(\bar a_n[g_1^2]-\bar a_n[g_2^2]\bigr)
    \nabla_vu_2\Bigr)\\
    &-2\bigl(g_1\bar b_n[g_1]-g_2\bar b_n[g_2]\bigr)
    \cdot\nabla_vu_2\\
    &-\bigl(\bar c_n[g_1]g_1-\bar c_n[g_2]g_2\bigr)u_2,
\end{aligned}
\end{equation*}
with $\bar u|_{t=0}=0$. We note that
\begin{align*}
    \|\bar a_n[g_1^2]-\bar a_n[g_2^2]\|_{L^\infty}
    &\lesssim_n R\|g_1-g_2\|_{L^2},\\
    \|g_1\bar b_n[g_1]-g_2\bar b_n[g_2]\|_{L^2}
    &\lesssim_n R\|g_1-g_2\|_{L^2},\\
    \|g_1\bar c_n[g_1]-g_2\bar c_n[g_2]\|_{L^2}
    &\lesssim_n R\|g_1-g_2\|_{L^2}.
\end{align*}
We test the difference equation by $\bar u$.
For the term containing the difference of the drift coefficients,
we use
\begin{align*}
    &\Big|\int_v\bar u\,
    \bigl(g_1\bar b_n[g_1]-g_2\bar b_n[g_2]\bigr)
    \cdot\nabla_vu_2\dd v\Big|\\
    \le&{}
    \|\bar u\|_{L^6}
    \|g_1\bar b_n[g_1]-g_2\bar b_n[g_2]\|_{L^2}
    \|\nabla_vu_2\|_{L^3}\\
    \le&{}
    \delta\|\nabla_v\bar u\|_{L^2}^2
    +C_{n,\delta}\|g_1-g_2\|_{L^2}^2.
\end{align*}
The other terms are controlled by the coefficient bounds above
and the uniform $H^2$ bound on $u_2$.
Choosing $\delta$ sufficiently small, we have 
\begin{align*}
    &\|\bar u(t)\|_{L^2}^2
    +n^{-1}\int_0^t
    \|\nabla_v\bar u(s)\|_{L^2}^2\dd s
    \notag\\
    \le&{}
    C\int_0^t\|\bar u(s)\|_{L^2}^2\dd s
    +CT_n\,d(g_1,g_2)^2.
\end{align*}
Grönwall's inequality implies
\begin{align*}
    \|\bar u(t)\|_{L^2}^2
    \le CT_ne^{CT_n}d(g_1,g_2)^2.
\end{align*}
Taking the supremum over $t\in[0,T_n]$ and then taking
square roots gives the contraction estimate \eqref{goal:app-1}
for $T_n\le1$.

\end{itemize}

We now take $T_n$ small enough that $C\sqrt{T_n}<1$.
The Banach fixed-point theorem gives a unique fixed point
$f_n=\Phi_n(f_n)$ in $\mathcal K_{T_n,R}^n$,
which solves \eqref{app-1}.

The exponential bound gives, for every $s\ge0$,
\begin{align*}
    \sup_{0\le t\le T_n}\int_v
    \langle v\rangle^s(f_n+f_n^2)\dd v<\infty.
\end{align*}

We have \eqref{cl:energy-app} by  testing \eqref{app-1} by $1$, $v$,
and $|v|^2$.

We are left to show the coercivity estimate \eqref{coe-app}. We repeat the proof of Lemma \ref{lem:coer}, and we choose the same $L$ such that
\begin{align*}
    \int_{B^L} f\dd v\ge \|f\|_{L^1}/2.
\end{align*}
For $n\ge2L$ and $|v|\le n/2$, we have
$|v-v_*|\le n$ for every $v_*\in B^L_{v_*}$. The proof of
Lemma~\ref{lem:coer} uses only the integral over this ball.
Since $A_n(r)\ge e^{-1}A(r)$ for $0\le r\le n$, we obtain the
required lower bound on $\{|v|\le n/2\}$. On $\{|v|\ge n/2\}$,
we have $\lambda_n=1$, so the artificial diffusion gives the bound
directly. For the finitely many $n<2L$, the term $n^{-1}\operatorname{I_3}$
gives the bound on $\{|v|\le n/2\}$. Hence, we have \eqref{coe-app} and 
\begin{align*}
    C_{\mathrm{coe},n}(t)
    =\min\left\{
        1,\,
        C_{0,n}\|f_0\|_{L^1}^2
        \min\left\{
            1,\frac{\|f_0\|_{L^1}^2}
            {8\|f_n\|_{L^2}^2}
        \right\}
    \right\}>0,
\end{align*}
where $C_{0,n}>0$ depends only on $\gamma$ and $\|f_n\|_{L^1_2}/\|f_0\|_{L^1}$.

\end{proof}

\section{Theorem~\ref{main-thm} in  Maxwellian case}\label{sec:Max}

We prove the Maxwellian case of Theorem~\ref{main-thm} in this section. We take $\{f_n\}$ to be the sequence of approximate solutions constructed in Section \ref{sec:app}.
We first establish uniform bounds on a time interval independent of $n$ in Section \ref{subsec-1:uni}. We then extend $f_n$ to a uniform time interval $[0,T]$ independent of $n$, and pass to the limit in the weak formulation in Section \ref{subsec-1:sol}. We show uniqueness and stability of weak solutions in Section \ref{subsec-1:sta}.

\subsection{Uniform bounds}\label{subsec-1:uni}

\begin{lemma}\label{lem:apri-max}
Let $f_n$ be the non-negative approximate solution in the Maxwellian case given by Lemma~\ref{lem:app-ext}. For $T>0$ sufficiently small, independently of $n$, we have
the following bounds whenever $f_n$ exists on $[0,T]$. All bounds are
uniform in $n$.
\begin{enumerate}[(i)]
\item We have
\begin{align*}
    \sup_{0\le t\le T}\|f_n\|_{L^2_v}
    +\int_0^T\|\nabla_v f_n\|_{L^2_v}^2\dd t\le C.
\end{align*}
The coercivity constant in Lemma~\ref{lem:app-ext}
has a uniform positive lower bound
\begin{align}
\label{coe:0}
    C_{\mathrm{coe},n}(t)\ge\COE>0
    \quad\text{for all $t\in[0,T]$ and $n\in\N_+$}.
\end{align}

    \item Let $s\in[1,\infty)$. If $\langle v\rangle^s f_0\in L^2_v$, then we have
    \begin{align*}
    \sup_{0\le t\le T}\|\langle v\rangle^s f_n\|_{L^2_v}+\int_0^T\|\langle v\rangle^s\nabla_v f_n\|_{L^2_v}^2\dd t\le C.
    \end{align*}

    \item Let $p\in(2,\infty)$. If $f_0\in L^p(\Do)$, then we have
     \begin{align*}
    \sup_{0\le t\le T}\|f_n\|_{L^p}+\int_0^T\|\nabla_v f_n^{\frac p2}\|_{L^2}^2\dd t\le C.
    \end{align*}
\end{enumerate}
\end{lemma}

\begin{proof}
\noindent{\bf (i). Uniform-$L^2$ bounds.}

By \eqref{cl:energy-app} and the uniform bound on
$v\cdot\nabla_v\lambda_n$, the approximate solutions have uniform
mass and energy bounds on bounded time intervals $[0,T_n]$
\begin{align*}
    \sup_{n,t}\|f_n\|_{L^1_2}<+\infty.
\end{align*}
We define
\begin{align*}
    \overline\alpha_n:=\overline a_n[f_n^2]
    +(n^{-1}+\lambda_n)I_3.
\end{align*}
Multiplying the approximate equation \eqref{app-1} by $f_n$
and integrating by parts, we have
\begin{align*}
    &\frac12\frac{\dd}{\dd t}\|f_n\|_{L^2_v}^2
    +\int_{\Do}(\nabla_v f_n)^T\overline\alpha_n\nabla_v f_n\dd v\\
    =&{}-\frac13\int_{\Do}f_n^3\overline c_n({f_n})\dd v
    +\int_{\Do} f_n\nabla_v f_n\cdot\nabla_v\lambda_n\dd v.
\end{align*}
By the coercivity estimate and the uniform mass and energy bounds,
we have
\begin{align*}
    (\nabla_v f_n)^T\overline\alpha_n\nabla_v f_n
    \ge C_{\mathrm{coe},n}(t)|\nabla_v f_n|^2,
    \qquad
    C_{\mathrm{coe},n}(t)\gtrsim(1+\|f_n\|_{L^2_v}^2)^{-3}.
\end{align*}
Since $|\overline c_n(f_n)|\lesssim\|f_n\|_{L^1_v}$
uniformly in $n$, the mass bound and the
Gagliardo--Nirenberg and Young inequalities give
\begin{align*}
    -\frac13\int_{\Do}f_n^3\overline c_n(f_n)\dd v
    &\lesssim \|f_n\|_{L^2_v}^{3/2}\|\nabla_v f_n\|_{L^2_v}^{3/2}\\
    &\le \frac12 C_{\mathrm{coe},n}(t)\|\nabla_v f_n\|_{L^2_v}^2
    +C C_{\mathrm{coe},n}(t)^{-3}\|f_n\|_{L^2_v}^6.
\end{align*}
For the cutoff term, integration by parts gives
\begin{align*}
    \Big|\int_{\Do} f_n\nabla_v f_n\cdot\nabla_v\lambda_n
    \dd v\Big|
    =\frac12\Big|\int_{\Do}f_n^2\Delta_v\lambda_n\dd v\Big|
    \lesssim n^{-2}\|f_n\|_{L^2_v}^2.
\end{align*}
Using the lower bound on $C_{\mathrm{coe},n}(t)$, we obtain
\begin{align}
\label{p-2}
    \frac{\dd}{\dd t}\|f_n\|_{L^2_v}^2
    &+C^{-1}(1+\|f_n\|_{L^2_v}^2)^{-3}
    \|\nabla_v f_n\|_{L^2_v}^2
    \notag\\
    &\le C(1+\|f_n\|_{L^2_v}^2)^9
    \|f_n\|_{L^2_v}^6
    +Cn^{-2}\|f_n\|_{L^2_v}^2.
\end{align}
Since \eqref{f:n-0} gives $\sup_n\|f_{n,0}\|_{L^2_v}<\infty$,
ODE comparison yields $T>0$, independent of $n$, such that
\begin{align*}
    \|f_n\|_{L^2_v}^2\le2\|f_{n,0}\|_{L^2_v}^2
\end{align*}
for every $t\in[0,T]$ in the interval of existence of $f_n$.
It follows from \eqref{coe} and the uniform $L^2_v$ bound that,
for every $n$ and every $t\in[0,T]$ in the interval of existence of $f_n$, we have
\begin{align*}
    C_{\mathrm{coe},n}(t)\ge
    \COE=\min\left\{
        1,\,
        C_0\|f_0\|_{L^1}^2
        \min\left\{
            1,\frac{\|f_0\|_{L^1}^2}
            {8\sup_{n,t}\|f_n\|_{L^2}^2}
        \right\}
    \right\}>0.
\end{align*}
Integrating \eqref{p-2} in time,
we have 
\begin{align*}
    \int_0^t\|\nabla_v f_n(s)\|_{L^2_v}^2\dd s\le C
\end{align*}
uniformly in $n$ and $t$ on the same interval $[0,T]$.

\medskip

\noindent{\bf {\rm (ii)}. Uniform weighted $L^2$-bounds.}

We multiply the approximation equation \eqref{app-1} by
$\langle v\rangle^{2s}f_n$ and integrating by parts, we obtain
\begin{align}
\label{p}
    \frac12\frac{\dd}{\dd t}\|\langle v\rangle^s f_n\|_{L^2_v}^2
    &+\int_{\Do}\langle v\rangle^{2s}
    (\nabla_v f_n)^T\overline\alpha_n\nabla_v f_n\dd v
    \notag\\
    &=-\int_{\Do}f_n(\nabla_v\langle v\rangle^{2s})^T
    \overline\alpha_n\nabla_v f_n\dd v
    \notag\\
    &\quad+\frac23\int_{\Do} f_n^3\overline b_n(f_n)\cdot
    \nabla_v\langle v\rangle^{2s}\dd v
    -\frac13\int_{\Do}\langle v\rangle^{2s} f_n^3
    \overline c_n(f_n)\dd v
    \notag\\
    &-\frac12\int_{\Do}f_n^2
    \nabla_v\langle v\rangle^{2s}\cdot\nabla_v\lambda_n\dd v
    -\frac12\int_{\Do}\langle v\rangle^{2s}f_n^2 \Delta \lambda_n\dd v.
\end{align}
By  \eqref{coe:0} and integration by parts, we have
\begin{equation}
\label{s-0}
\begin{aligned}
    \int_{\Do}\langle v\rangle^{2s}
    (\nabla_v f_n)^T\overline\alpha_n\nabla_v f_n\dd v
    &\ge {\COE}
    \|\langle v\rangle^s\nabla_v f_n\|_{L^2_v}^2\\
    &\ge {\COE}
    \|\nabla_v(\langle v\rangle^s f_n)\|_{L^2_v}^2,
\end{aligned}
\end{equation}
where the last inequality follows from
\begin{align*}
    \Delta_v\langle v\rangle^s
    =s\langle v\rangle^{s-4}\bigl(3+(s+1)|v|^2\bigr)\ge0.
\end{align*}

Since $\nabla_v\langle v\rangle^{2s}$ is parallel to $v$, the identity
\begin{align*}
    v^Ta_n(v-v_*)v
    =e^{-|v-v_*|^2/n^2}
    \bigl(|v|^2|v_*|^2-(v\cdot v_*)^2\bigr)
\end{align*}
and $n^{-1}+\lambda_n\lesssim1$ imply that
\begin{align*}
    \frac{(\nabla_v\langle v\rangle^{2s})^T
    \overline\alpha_n\nabla_v\langle v\rangle^{2s}}
    {\langle v\rangle^{2s}}
    \lesssim_s
    \langle v\rangle^{2s-2}
    \Big(\int_{\Do}|v_*|^2f_n^2(v_*)\dd v_*+1\Big).
\end{align*}

By Young's inequality and interpolation for $s\ge1$, we get
\begin{align*}
    &\Big|\int_{\Do}f_n(\nabla_v\langle v\rangle^{2s})^T
    \overline\alpha_n\nabla_v f_n\dd v\Big|\\
    \le&{}\frac14\int_{\Do}\langle v\rangle^{2s}
    (\nabla_v f_n)^T\overline\alpha_n\nabla_v f_n\dd v
    +C\|\langle v\rangle^{s-1}f_n\|_{L^2_v}^2
    \big(\|\langle v\rangle f_n\|_{L^2_v}^2+1\big)\\
    \le&{}\frac14\int_{\Do}\langle v\rangle^{2s}
    (\nabla_v f_n)^T\overline\alpha_n\nabla_v f_n\dd v
    +C\big(1+\|f_n\|_{L^2_v}^2\big)
    \|\langle v\rangle^s f_n\|_{L^2_v}^2.
\end{align*}
The $L^1_2$ bound gives $|\overline b_n(f_n)|\lesssim\langle v\rangle$
and $|\overline c_n(f_n)|\lesssim1$. Thus the two terms
containing $\overline b_n(f_n)$ and $\overline c_n(f_n)$ on the
right-hand side of \eqref{p} are bounded in absolute value by
$C\int_{\Do}\langle v\rangle^{2s}f_n^3\dd v$. By Hölder's inequality,
the Gagliardo--Nirenberg inequality, and the bounds from {\rm (i)},
we have
\begin{align*}
    \int_{\Do}\langle v\rangle^{2s} f_n^3\dd v
    &\le \|f_n\|_{L^2_v}
    \|\langle v\rangle^s f_n\|_{L^4_v}^2\\
    &\lesssim \|f_n\|_{L^2_v}
    \|\langle v\rangle^s f_n\|_{L^2_v}^{1/2}
    \|\nabla_v(\langle v\rangle^s f_n)\|_{L^2_v}^{3/2}\\
    &\le \frac14 \COE
    \|\nabla_v(\langle v\rangle^s f_n)\|_{L^2_v}^2
    +C\|\langle v\rangle^s f_n\|_{L^2_v}^2.
\end{align*}
The correction $\lambda_n$ term is bounded by, up to a constant, $n^{-2}\|\langle v\rangle^s f_n\|_{L^2_v}^2$.

Combining these estimates with \eqref{p} and \eqref{s-0}, we obtain
\begin{equation*}
\begin{aligned}
    \frac{\dd}{\dd t}\|\langle v\rangle^s f_n\|_{L^2_v}^2
    +\COE\|\langle v\rangle^s\nabla_v f_n\|_{L^2_v}^2
    \lesssim \|\langle v\rangle^s f_n\|_{L^2_v}^2.
\end{aligned}
\end{equation*}
By \eqref{f:n-0}, the uniform moment bounds for $G_n$, and
the weighted Young inequality, we have
$\sup_n\|\langle v\rangle^s f_{n,0}\|_{L^2_v}<\infty$.
Grönwall's inequality and integration in time give {\rm (ii)}
for $f_n$, uniformly in $n$ on the uniform time interval $[0,T]$ we obtained in {\rm (i)}.

\medskip

\noindent{\bf {\rm (iii)}. Uniform $L^p$-bounds.}

Let $2<p<\infty$ and assume that $f_0\in L^p(\Do)$. Testing the
approximation equation \eqref{app-1} by $ f_n^{p-1}$
and integrating by parts, we obtain
\begin{equation*}
\begin{aligned}
    \frac1p\frac{\dd}{\dd t}\int_{\Do}f_n^p\dd v
    ={}&-(p-1)\int_{\Do}f_n^{p-2}
    (\nabla_v f_n)^T\overline\alpha_n\nabla_v f_n\dd v\\
    &-\frac{p-1}{p+1}\int_{\Do}f_n^{p+1}
    \overline c_n(f_n)\dd v
    -\frac{p-1}{p}\int_{\Do}f_n^p\Delta_v\lambda_n\dd v\\
    =:&{}-A_n+B_n+C_n.
\end{aligned}
\end{equation*}

By using \eqref{coe:0}, we have
\begin{equation*}
    A_n\ge\frac{4(p-1)}{p^2}\COE
    \|\nabla_v f_n^{\frac p2}\|_{L^2_v}^2.
\end{equation*}
As in {\rm (ii)}, Hölder's and Gagliardo--Nirenberg inequalities give
\begin{align*}
    |B_n|
    &\lesssim \|f_n\|_{L^2_v}\|f_n^{\frac p2}\|_{L^4_v}^2\\
    &\lesssim \|f_n\|_{L^2_v}
    \|f_n^{\frac p2}\|_{L^2_v}^{1/2}
    \|\nabla_v f_n^{\frac p2}\|_{L^2_v}^{3/2}\\
    &\le \delta\|\nabla_v f_n^{\frac p2}\|_{L^2_v}^2
    +C\|f_n\|_{L^p(\Do)}^p,
\end{align*}
where we used Young's inequality and the uniform $L^2_v$
bound from {\rm (i)} in the last inequality.
Since $\|\Delta_v\lambda_n\|_{L^\infty}\lesssim n^{-2}$, we have
$|C_n|\lesssim n^{-2}\|f_n\|_{L^p}^p$ uniformly in $n$.
Then 
Grönwall's inequality and integration in time give {\rm (iii)}.

\end{proof}

\subsection{Existence of weak solutions}\label{subsec-1:sol}

\begin{lemma}\label{lem:ext-max}
Let $\varepsilon\in(0,1)$ be fixed. Let $f_0\in L^1_2\cap L^2_{1+\varepsilon}(\R^3)$ be non-negative.
Let $f_n$ be the weak solution in the Maxwellian case given by
Lemma~\ref{lem:app-ext} with initial datum $f_{n,0}$ defined in \eqref{f:n-0}.

Then there exist $T>0$ and a non-negative weak solution $f\in L^\infty([0,T];L^2(\Do))\cap L^2([0,T];H^1(\Do))$ with
initial datum $f_0$ such that, up to a subsequence,
\begin{align*}
    f_n\to f\quad\text{strongly in $L^2([0,T];L^2(B^R_v))$ for all $R\ge 1$}.
\end{align*}
Moreover, for every $t\in[0,T]$, we have conservation of
mass, momentum and energy
\begin{align*}
    \int_{\Do}(1,v,|v|^2)f_t(v)\dd v
    =\int_{\Do}(1,v,|v|^2)f_0(v)\dd v.
\end{align*}

If in addition $f_0\in L^4(\Do)$, then we have $f\in L^\infty([0,T];L^4(\R^3))$
and $f^2\in L^2([0,T];H^1(\Do))$.
If $\langle v\rangle^3 f_0\in L^2(\Do)$, then we have
$f\in L^\infty([0,T];L^2_{3/2}(\R^3))\cap L^2([0,T];H^{1}_{3/2}(\Do))$.
\end{lemma}

\begin{proof}

We first justify that the approximate solutions exist on a
common interval $[0,T]$. Choose $T$ as in
Lemma~\ref{lem:apri-max}. For each fixed $n$, it suffices to continue
$f_n$ up to $T$ using bounds that may depend on $n$.
Since $f_{n,0}\in L^6_v$ by \eqref{f:n-0}, the estimate in the proof of
Lemma~\ref{lem:apri-max}-{\rm (iii)} with $p=6$ gives a bound on
$\|f_n\|_{L^6_v}$ up to $T$ on the interval of existence of $f_n$.

We now repeat the $H^2$-estimate in the proof of
Lemma~\ref{lem:app-ext}. The coefficient bounds \eqref{useful-1}
hold on the same interval by the $L^2_v$ bound in
Lemma~\ref{lem:apri-max}-{\rm (i)}. For the products in \eqref{key},
we use the product rule, the Gagliardo--Nirenberg inequality
$\|\nabla_v f_n\|_{L^4}^2\lesssim
\|f_n\|_{L^6}\|\nabla_v^2 f_n\|_{L^3}$, and Sobolev interpolation to obtain
\begin{align*}
    \|f_n\nabla f_n\|_{H^1}
    +\|f_n^2\|_{H^1}
    &\lesssim
    \|f_n\|_{L^6}\|f_n\|_{H^2}^{1/2}\|f_n\|_{H^3}^{1/2}.
\end{align*}
Using the $L^6_v$ bound and Young's inequality in the $H^2$ estimate, we obtain
\begin{align*}
    \frac{\dd}{\dd t}\|f_n\|_{H^2_v}^2
    +\frac{1}{2n}\|\nabla_v f_n\|_{H^2_v}^2
    \lesssim_n \|f_n\|_{H^2_v}^2+1.
\end{align*}
It follows that $\|f_n\|_{H^2_v}$ remains bounded up to $T$.
The exponential supersolution from Lemma~\ref{lem:app-ext} then gives
an exponential upper bound uniform in $t$ for this fixed $n$.
Consequently, the fixed-point argument can be restarted with a
positive existence time independent of the restart time. This extends
$f_n$ to $[0,T]$, where the estimates of Lemma~\ref{lem:apri-max}-{\rm (i)} and {\rm (ii)} with $s=1+\varepsilon$ hold
uniformly in $n$. Moreover, the mass and energy bounds in
Lemma~\ref{lem:app-ext} give $\sup_n\|f_n\|_{L^\infty_tL^1_2}<+\infty$.

By the construction of $f_{n,0}$ in \eqref{f:n-0}, we have $f_{n,0}\to f_0$ in $L^1(\Do)$. We note that $a_n$ and $b_n$ converge locally uniformly
to $a$ and $b$, respectively, and satisfy the same growth bounds
uniformly in $n$.

Let $\varphi\in C_c^\infty([0,T)\times\R^3)$ be supported in
$[0,T)\times B^L_v$ for some $L>1$. Concerning the collision term, we have
\begin{align*}
    &\Big|\int_{\R^6}
    \bigl(\nabla_v^2\varphi:a_n
    +(\nabla_v\varphi-\nabla_{v_*}\varphi_*)\cdot b_n\bigr)
    f_nf_{n*}^2\dd v_*\dd v\Big|\\
   \lesssim_{L}&{}\|\varphi\|_{W^{2,\infty}}
    \int_{B^L_v\times\R^3_{v_*}}
    \bigl(\langle v_*\rangle^2f_nf_{n*}^2
    +\langle v_*\rangle f_n^2f_{n*}\bigr)\dd v_*\dd v\\
   \lesssim_{L}&{}\|\varphi\|_{W^{2,\infty}}
    \|f_n\|_{L^1_1}\|f_n\|_{L^2_1}^2.
\end{align*}
Concerning the artificial diffusion terms, we have
\begin{align*}
    &\Big|\int_{\Do}\varphi\bigl((n^{-1}+\lambda_n)\Delta_v f_n
    -f_n\Delta_v\lambda_n\bigr)\dd v\Big|\\
   =&{}\Big|\int_{\Do}f_n\bigl((n^{-1}+\lambda_n)\Delta_v\varphi
    +2\nabla_v\lambda_n\cdot\nabla_v\varphi\bigr)\dd v\Big|\\
    \lesssim&{} \|\varphi\|_{W^{2,\infty}}\|f_n\|_{L^1}.
\end{align*}
Hence, on each fixed ball $B^L_v$, we have
\begin{align*}
    \sup_n\|\d_t f_n\|_{L^1([0,T];W^{-2,1}(B^L_v)})<\infty.
\end{align*}

By Lemma~\ref{lem:apri-max}-{\rm (i)} and the Aubin--Lions lemma on bounded velocity balls,
up to a subsequence, we have 
\begin{align*}
    f_n\to f\quad\text{{in}}\quad L^2([0,T];L^2(B^R_v))\quad\text{for all $R\ge1$}.
\end{align*}
Together with the uniform-in-time $L^1_v$ and $L^2_v$ bounds, this
gives convergence of $f_nf_{n*}^2$ and $f_n^2f_{n*}$
to $ff_*^2$ and $f^2f_*$, respectively, in
$L^1([0,T]\times B^R_v\times B^R_{v_*})$.

We note that
\begin{align*}
    \int_{(B^R_v)^c}\langle v\rangle^2 f_n^2\dd v
    &\le R^{-2\varepsilon}
    \|\langle v\rangle^{1+\varepsilon}f_n\|_{L^\infty_tL^2_v}^2,\\
    \int_{(B^R_v)^c}\langle v\rangle f_n\dd v
    &\le R^{-1}\|\langle v\rangle^2 f_n\|_{L^\infty_tL^1_v},
\end{align*}
and both right-hand sides tend to zero as $R\to\infty$ uniformly in $n$.
For fixed $\varphi$, we then pass to
the limit in the collision term by first letting $n\to\infty$ and then letting $R\to\infty$.
For $n$ large enough, the $\lambda_n$ terms vanish
on the support of $\varphi$. Thus the only remaining artificial
diffusion term is $n^{-1}\int_0^T\int_{\Do}f_n\Delta_v\varphi\dd v\dd t$,
which tends to zero by the uniform mass bound.
It follows that $f$ satisfies the weak formulation with initial datum $f_0$.
The weak formulation gives continuity in time against test functions in $W^{2,\infty}$. By density and the uniform $L^2_v$
bound, $f$ has a weakly continuous $L^2_v$ representative on $[0,T]$.

We are left to pass to the limit in the approximate conservation laws
\eqref{cl:energy-app}.  By \eqref{f:n-0}, we have $f_{n,0}\to f_0$
in $L^1_2$. The diffusion correction terms vanish, since $|\nabla_v\lambda_n|\lesssim n^{-1}$ and
\begin{gather*}
    |\lambda_n|+|v\cdot\nabla_v\lambda_n|
    \lesssim \mathbb{1}_{\{|v|\ge n/4\}},\\
    \sup_{0\le t\le T}
    \Big|\int_{\Do}(v,|v|^2)
    \bigl(f_n(t,v)-f_{n,0}(v)\bigr)\dd v\Big|
    \lesssim_T n^{-1}.
\end{gather*}
The uniform $L^1_2$ bounds control the mass and momentum tails.
Together with local strong convergence, we have conservation of mass and momentum.

For the energy conservation law, we test the weak formulation by
$|v|^2\chi_m$. The collision integrand tends to zero pointwise as
$m\to\infty$ and is bounded in absolute value by $C|v-v_*|^2ff_*^2$.
Since $f\in L^\infty_tL^1_2$ and $\langle v\rangle f\in L^\infty_tL^2_v$,
we may pass to the limit by the dominated convergence theorem.

To obtain the propagation of regularity, we pass to the limit in the estimates of Lemma~\ref{lem:apri-max}-{\rm (ii)} and {\rm (iii)}.

\end{proof}

\subsection{Uniqueness and stability}\label{subsec-1:sta}
\begin{lemma}[$L^2$-stability and uniqueness]
Let $f_1$ and $f_2$ be two solutions on $[0,T]$ constructed as in
Lemma~\ref{lem:ext-max}, whose initial data have the same mass and momentum.
We assume in addition that
\begin{align*}
    f_2\in L^\infty_tL^6_v,\quad
    \langle v\rangle^2\nabla_v f_2\in L^2_tL^2_v
    \quad\text{and}\quad
    \langle v\rangle^2 f_i\in L^\infty_tL^2_v,\quad i=1,2.
\end{align*}
Then, for almost every $t\in[0,T]$, we have
\begin{align*}
    \|f_1(t)-f_2(t)\|_{L^2_v}
    &\le \|f_1(0)-f_2(0)\|_{L^2_v}\\
    &\quad\times
    \exp\Big(C\int_0^t
    \big(1+\|\nabla_v f_2(s)\|_{L^2_2}^2\big)
    \dd s\Big),
\end{align*}
where $C$ depends only on the uniform bounds in the statement and
the lower bound on the coercivity constant.
In particular, if $f_1(0)=f_2(0)$, then $f_1=f_2$ almost everywhere
on $[0,T]\times\Do$.

\end{lemma}

\begin{proof}
Let $\bar f=f_1-f_2$. By Lemma~\ref{lem:ext-max},
both solutions conserve mass and momentum.
Since $b(v-v_*)=-2(v-v_*)$ and the two
solutions have the same mass and momentum, we have $\bar b(\bar f)=0$.
Thus $\bar f$ has initial datum $\bar f(0)=f_1(0)-f_2(0)$ and satisfies
\begin{equation*}
\begin{aligned}
    \d_t\bar f
    ={}&\nabla_v\cdot\big(\bar a(f_1^2)\nabla_v\bar f
    +\bar a(f_1^2-f_2^2)\nabla_v f_2\big)\\
    &-\nabla_v\cdot\big(\bar b(f_1)(f_1+f_2)\bar f\big).
\end{aligned}
\end{equation*}
We test this equation by $\chi_m^2\bar f$.
The diffusion fluxes belong to $L^2$ in time and velocity on bounded
velocity sets by Lemma~\ref{lem:ext-max}.
For the drift term, we write
$(f_1+f_2)\bar f=\bar f^2+2f_2\bar f$. The mixed flux belongs locally
to $L^2$ since $f_2\in L^\infty_tL^6_v$ and $\bar f\in L^2_tL^3_v$.
For the quadratic term, we justify the test by truncation and integration
by parts, using $\nabla_v\cdot(\bar b(f_1)\bar f^2)\in L^1_{\rm loc}$
and $|\bar f|^3\in L^1([0,T]\times\Do)$.

By symmetry of $\bar a(f_1^2)$, we have
\begin{equation*}
\begin{aligned}
    &\int_{\Do}\nabla_v(\chi_m^2\bar f)\cdot
    \bar a(f_1^2)\nabla_v\bar f\dd v\\
    =&{}\int_{\Do}
    \big(\nabla_v(\chi_m\bar f)\big)^T
    \bar a(f_1^2)\nabla_v(\chi_m\bar f)\dd v\\
    &-\int_{\Do}\bar f^2
    \big(\nabla_v(\chi_m)\big)^T
    \bar a(f_1^2)\nabla_v(\chi_m)\dd v\\
    \ge&{} \COE
    \|\nabla_v(\chi_m\bar f)\|_{L^2_v}^2
    -C\|\bar f\|_{L^2_v}^2,
\end{aligned}
\end{equation*}
where Lemma~\ref{lem:coer}, the positive mass, and the uniform
$L^1_2$ and $L^2_v$ bounds ensure that the coercivity constant
$\COE>0$ is independent of time. For the last integral, we use
$|\bar a(f_1^2)|\lesssim\langle v\rangle^2
\|\langle v\rangle f_1\|_{L^2_v}^2$ and
$ \langle v\rangle|\nabla_v\chi_m|\lesssim1$ uniformly in $m$.

By the kernel bound and the Cauchy--Schwarz inequality, we have
\begin{align*}
    |\bar a(f_1^2-f_2^2)|
    \lesssim \langle v\rangle^2
    \|\bar f\|_{L^2_v}
    \sum_{i=1}^2\|\langle v\rangle^2 f_i\|_{L^2_v}.
\end{align*}
Using the uniform $L^2_2$ bounds on $f_i$ and
$|\nabla_v\chi_m|\lesssim1$, we have
\begin{align*}
    &\Big|\int_{\Do}\nabla_v(\chi_m^2\bar f)
    \cdot\bar a(f_1^2-f_2^2)\nabla_v f_2\dd v\Big|\\
   \le&{}\delta\|\nabla_v\bar f\|_{L^2_v}^2
    +C_\delta\big(1+\|\langle v\rangle^2 \nabla_vf_2\|_{L^2_v}^2\big)
    \|\bar f\|_{L^2_v}^2.
\end{align*}

For the drift term, by Hölder's inequality and Sobolev embedding, we have
\begin{align*}
    \|\langle v\rangle f_2\|_{L^6_v}^4
    \le \|f_2\|_{L^6_v}^2\|\langle v\rangle^2 f_2\|_{L^6_v}^2\lesssim 1+\|\langle v\rangle^2\nabla_v f_2\|_{L^2_v}^2,
\end{align*}
where we use the uniform $L^6_v$ and $L^2_2$ bounds on $f_2$.
We integrate by parts in the term containing $\bar f^2$. Since
$|\bar b(f_1)|\lesssim\langle v\rangle$,
$|\bar c(f_1)|\lesssim1$, and
$\langle v\rangle|\nabla_v\chi_m^2|\lesssim1$, we have
\begin{align*}
    &\Big|\int_{\Do}\nabla_v(\chi_m^2\bar f)
    \cdot\bar b(f_1)(f_1+f_2)\bar f\dd v\Big|\\
    \lesssim&{}\|\bar f\|_{L^4_v}^2
    \big(\|\bar f\|_{L^2_v}+\|f_2\|_{L^2_v}\big)
    +\|\nabla_v\bar f\|_{L^2_v}
    \|\langle v\rangle f_2\|_{L^6_v}\|\bar f\|_{L^3_v}\\
    \le&{}\delta\|\nabla_v\bar f\|_{L^2_v}^2
    +C_\delta\big(1+\|\langle v\rangle^2\nabla_v f_2\|_{L^2_v}^2\big)
    \|\bar f\|_{L^2_v}^2,
\end{align*}
where we use the Gagliardo--Nirenberg and Young inequalities.

We integrate the energy inequality in time and let $m\to\infty$.
We note that $\chi_m\bar f\to\bar f$
strongly in $L^2([0,T];H^1(\R^3))$.
By dominated convergence,  the cut-off converges to $\frac12\|\bar f(t)\|_{L^2_v}^2$
for almost every $t\in[0,T]$.
Choosing $\delta>0$ sufficiently small, we have
\begin{align*}
    \frac12\|\bar f(t)\|_{L^2_v}^2
    &\le \frac12\|\bar f(0)\|_{L^2_v}^2\\
    &\quad+C\int_0^t
    \big(1+\|\langle v\rangle^2\nabla_v f_2(s)\|_{L^2_v}^2\big)
    \|\bar f(s)\|_{L^2_v}^2\dd s.
\end{align*}
Since $\langle v\rangle^2\nabla_vf_2\in L^2_tL^2_v$,
Grönwall's inequality implies
\begin{align*}
    \|\bar f(t)\|_{L^2_v}^2
    &\le \|\bar f(0)\|_{L^2_v}^2
    \exp\Big(C\int_0^t
    \big(1+\|\langle v\rangle^2\nabla_v f_2(s)\|_{L^2_v}^2\big)
    \dd s\Big).
\end{align*}
This proves the stability estimate. In particular, if $f_1(0)=f_2(0)$,
then $\bar f=0$ almost everywhere on $[0,T]\times\Do$.
\end{proof}

\section{Theorem~\ref{main-thm} in hard potential case}\label{sec:hard}

We prove the hard potential case of Theorem~\ref{main-thm} in this section. We take $\{f_n\}$ to be the sequence of approximate solutions constructed in Section \ref{sec:app}.
We first establish uniform bounds on a time interval independent of $n$ in Section \ref{subsec-2:uni}. We then extend $f_n$ to a uniform time interval $[0,T]$ independent of $n$, and pass to the limit in the weak formulation in Section \ref{subsec-2:sol}. We show uniqueness and stability of weak solutions in Section \ref{subsec-2:sta}.

\subsection{Uniform bounds}\label{subsec-2:uni}

\begin{lemma}\label{lem:apri-hard}
Let $f_n$ be the weak solution in the hard potential case
$0<\gamma\le1$ given by
Lemma~\ref{lem:app-ext}, with initial datum $f_{n,0}$.
For $T>0$ sufficiently small, independently of $n$, we have
the bound in {\rm (i)} whenever $f_n$ exists on $[0,T]$.
In each of {\rm (ii)}--{\rm (iv)}, the estimates hold on a
possibly shorter interval $[0,T']$, where $0<T'\le T$ may depend on
the part but is independent of $n$.
All bounds are uniform in $n$.
\begin{enumerate}[(i)]
    \item We have
    \begin{align*}
        \sup_{0\le t\le T}\|f_n\|_{L^2_v}
        +\int_0^T\|\langle v\rangle^{\gamma/2}\nabla_v f_n\|_{L^2_v}^2
        \dd t\le C.
    \end{align*}

The coercivity constant in Lemma~\ref{lem:app-ext}
has a uniform positive lower bound
\begin{align}
\label{coe:1}
    C_{\mathrm{coe},n}(t)\ge\COE>0
    \quad\text{for all $t\in[0,T]$ and $n\in\N_+$}.
\end{align}

    \item Let $s_1\ge\gamma/2$ and $s_2>\gamma$.
    If $\langle v\rangle^{s_1}f_0\in L^2_v$ and
    $\langle v\rangle^{2+s_2}f_0\in L^1_v$, 
    then we have
    \begin{gather*}
        \sup_{0\le t\le T'}\|\langle v\rangle^{s_1}f_n\|_{L^2_v}
        +\int_0^{ T'}\|\langle v\rangle^{s_1+\gamma/2}\nabla_v f_n\|_{L^2_v}^2
        \dd t\le C,\\
        \sup_{0\le t\le T'}\|\langle v\rangle^{2+s_2}f_n\|_{L^1_v}
        +\int_0^{T'}\|\langle v\rangle^{2+s_2+\gamma}f_n^2\|_{L^1_v}
        \dd t\le C.
    \end{gather*}

    \item Let $p\in(2,\infty)$ and $\alpha>\gamma$. If
    $f_0\in L^p\cap L^2_{\gamma}\cap L^1_{2+\alpha}(\Do)$
    is non-negative, then we have
    \begin{align*}
        \sup_{0\le t\le T'}\|f_n\|_{L^p}
        +\int_0^{T'}\|\langle v\rangle^{\gamma/2}\nabla_v f_n^{\frac p2}\|_{L^2}^2\dd t\le C.
    \end{align*}

    \item Let $s=2+\gamma$. If $\langle v\rangle^s f_0\in H^1_v$,
    then we have
    \begin{align*}
        \sup_{0\le t\le T'}\|\langle v\rangle^s
        f_n\|_{H^1_v}
        +\int_0^{T'}\|\langle v\rangle^{s+\gamma/2}
        \nabla_v f_n\|_{H^1_v}^2\dd t\le C.
    \end{align*}
\end{enumerate}
\end{lemma}

\begin{proof}
\noindent{\bf {\rm (i)}. Uniform $L^2$-bounds.}

By Lemma \ref{lem:app-ext}, we define the full diffusion matrix as follows 
\begin{align*}
    \overline\alpha_n
    =\overline a_n(f_n^2)
    +\bigl(n^{-1}+\langle v\rangle^\gamma\lambda_n\bigr)\operatorname{I_3}.
\end{align*}
Then we have
\begin{align*}
    \int_{\Do}(\nabla_v f_n)^T\overline\alpha_n\nabla_v f_n\dd v
    &\ge C_{\mathrm{coe},n}(t)
    \|\langle v\rangle^{\gamma/2}\nabla_v f_n\|_{L^2_v}^2.
\end{align*}
Multiplying the approximation equation \eqref{app-1} by
$f_n$, we have
\begin{equation}
\label{p-hard}
\begin{aligned}
    &\frac12\frac{\dd}{\dd t}\|f_n\|_{L^2_v}^2
    +\int_{\Do}(\nabla_v f_n)^T\overline\alpha_n\nabla_v f_n\dd v\\
    =&{}-\frac13\int_{\Do}f_n^3\overline c_n(f_n)\dd v
    +\int_{\Do}f_n\nabla_v f_n\cdot
    \nabla_v(\langle v\rangle^\gamma\lambda_n)\dd v.
\end{aligned}
\end{equation}

Using the common positive mass and the uniform $L^1_2$ bound
from \eqref{cl:energy-app}, we obtain
\begin{align*}
    C_{\mathrm{coe},n}(t)
    &\gtrsim
   \min\left\{1,\,
    \|f_n\|_{L^1}^2
    \Big(\min\left\{
        1,\frac{\|f_n\|_{L^1}^2}{8\|f_n\|_{L^2_v}^2}
    \right\}\Big)^{3+\gamma}\right\}
    \gtrsim (1+\|f_n\|_{L^2_v}^2)^{-(3+\gamma)}.
\end{align*}

The $L^1_2$ bound gives $|\overline c_n(f_n)|\lesssim
\langle v\rangle^\gamma$. Thus the first term on the
right-hand side of \eqref{p-hard} is bounded in absolute value by
$C\int_{\Do}\langle v\rangle^\gamma f_n^3\dd v$.
For the second term, integration by parts and the uniform
bound on $\Delta_v(\langle v\rangle^\gamma\lambda_n)$ give
\begin{align*}
    \Big|\int_{\Do}f_n\nabla_v f_n\cdot
    \nabla_v(\langle v\rangle^\gamma\lambda_n)\dd v\Big|
    =\frac12\Big|\int_{\Do}f_n^2
    \Delta_v(\langle v\rangle^\gamma\lambda_n)\dd v\Big|
    \lesssim\|f_n\|_{L^2_v}^2.
\end{align*}
By Hölder's and Gagliardo--Nirenberg inequalities,
\begin{align*}
    \int_{\Do}\langle v\rangle^\gamma f_n^3\dd v
    &\le \|f_n\|_{L^2_v}\|\langle v\rangle^{\gamma/2}f_n\|_{L^4_v}^2\\
    &\lesssim
    \|f_n\|_{L^2_v}\|\langle v\rangle^{\gamma/2}f_n\|_{L^1_v}^{1/5}
    \|\nabla_v(\langle v\rangle^{\gamma/2}f_n)\|_{L^2_v}^{9/5}.
\end{align*}
Using the $L^1_2$ bound and Young's inequality, we obtain
\begin{align*}
    C\int_{\Do}\langle v\rangle^\gamma f_n^3\dd v
    \le{}&\frac14 C_{\mathrm{coe},n}(t)
    \|\nabla_v(\langle v\rangle^{\gamma/2}f_n)\|_{L^2_v}^2
    +C C_{\mathrm{coe},n}(t)^{-9}\|f_n\|_{L^2_v}^{10}.
\end{align*}
Since $\Delta_v\langle v\rangle^{\gamma/2}\ge0$, integration
by parts gives
\begin{align*}
    \|\nabla_v(\langle v\rangle^{\gamma/2}f_n)\|_{L^2_v}^2
    &=
    \|\langle v\rangle^{\gamma/2}\nabla_v f_n\|_{L^2_v}^2
    -\int_{\Do}\langle v\rangle^{\gamma/2}
    (\Delta_v\langle v\rangle^{\gamma/2})f_n^2\dd v\\
    &\le \|\langle v\rangle^{\gamma/2}\nabla_v f_n\|_{L^2_v}^2.
\end{align*}

Combining these estimates with \eqref{p-hard}, substituting the
lower bound on $C_{\mathrm{coe},n}(t)$, and using $0<\gamma\le1$,
we obtain
\begin{align}
\label{p-2-hard}
    \frac{\dd}{\dd t}\|f_n\|_{L^2_v}^2
    &+C^{-1}(1+\|f_n\|_{L^2_v}^2)^{-(3+\gamma)}
    \|\langle v\rangle^{\gamma/2}\nabla_v f_n\|_{L^2_v}^2
    \lesssim 1+\|f_n\|_{L^2_v}^{82}.
\end{align}
By ODE comparison and the uniform $L^2_v$ bound on $f_{n,0}$,
for $T>0$ sufficiently small, we have 
$f_n\in L^\infty_tL^2_v$ uniformly in $n$.
It follows that $C_{\mathrm{coe},n}(t)$ has a
 uniform positive lower bound on $[0,T]$
\begin{align*}
    C_{\mathrm{coe},n}(t)\ge
    \COE=\min\left\{
        1,\,
        C_0\|f_0\|_{L^1}^2
        \min\left\{
            1,\frac{\|f_0\|_{L^1}^2}
            {8\sup_{n,t}\|f_n\|_{L^2}^2}
        \right\}
    \right\}>0.
\end{align*}
Integrating \eqref{p-2-hard} in time, we obtain
$\langle v\rangle^{\gamma/2}\nabla_v f_n\in L^2_tL^2_v$.
Consequently, $\nabla_v(\langle v\rangle^{\gamma/2}f_n)\in L^2_tL^2_v$.

\medskip

\noindent{\bf {\rm (ii)}. Uniform weighted $L^2$-and $L^1$-bounds.}

We multiply the approximation equation
\eqref{app-1} by $\langle v\rangle^{2s_1}f_n$ to obtain
\begin{equation}
    \label{p-hard-weighted}
\begin{aligned}
    \frac12\frac{\dd}{\dd t}\|\langle v\rangle^{s_1}f_n\|_{L^2_v}^2
    &+\int_{\Do}\langle v\rangle^{2s_1}
    (\nabla_v f_n)^T\overline\alpha_n\nabla_v f_n\dd v
    \notag\\
    &=-\int_{\Do}f_n(\nabla_v\langle v\rangle^{2s_1})^T
    \overline\alpha_n\nabla_v f_n\dd v
    \notag\\
    &\quad+\frac23\int_{\Do}f_n^3\overline b_n(f_n)\cdot
    \nabla_v\langle v\rangle^{2s_1}\dd v
    -\frac13\int_{\Do}\langle v\rangle^{2s_1}
    f_n^3\overline c_n(f_n)\dd v
    \notag\\
    &\quad+\frac12\int_{\Do}f_n^2
    \nabla_v\langle v\rangle^{2s_1}\cdot
    \nabla_v(\langle v\rangle^\gamma\lambda_n)\dd v
    \notag\\
    &\quad-\frac12\int_{\Do}\langle v\rangle^{2s_1}f_n^2
    \Delta_v(\langle v\rangle^\gamma\lambda_n)\dd v.
\end{aligned}
\end{equation}
We note that 
\begin{align*}
    \Delta_v\langle v\rangle^{s_1+\gamma/2}
    =(s_1+\gamma/2)\langle v\rangle^{s_1+\gamma/2-4}
    \bigl(3+(1+s_1+\gamma/2)|v|^2\bigr)\ge0,
\end{align*}
the coercivity estimate and integration by parts imply
\begin{align*}
    \int_{\Do}\langle v\rangle^{2s_1}
    (\nabla_v f_n)^T\overline\alpha_n\nabla_v f_n\dd v
    &\ge \COE 
    \|\langle v\rangle^{s_1+\gamma/2}\nabla_v f_n\|_{L^2_v}^2\\
    &\ge \COE 
    \|\nabla_v(\langle v\rangle^{s_1+\gamma/2}f_n)\|_{L^2_v}^2.
\end{align*}

Since $\nabla_v\langle v\rangle^{2s_1}$ is parallel to $v$, the identity
\begin{equation*}
    v^Ta_n(v-v_*)v
    =(|v-v_*|^2+n^{-2})^{\gamma/2}
    e^{-|v-v_*|^2/n^2}
    \bigl(|v|^2|v_*|^2-(v\cdot v_*)^2\bigr)
\end{equation*}
ensures that
\begin{align*}
    \frac{(\nabla_v\langle v\rangle^{2s_1})^T
    \overline\alpha_n\nabla_v\langle v\rangle^{2s_1}}
    {\langle v\rangle^{2s_1}}
    \lesssim 
    \langle v\rangle^{2s_1+\gamma-2}
    \Big(1+\int_{\Do}\langle v\rangle^{2+\gamma}
    f_{n}^2\dd v\Big).
\end{align*}
By Young's inequality, we have 
\begin{align*}
    &\Big|\int_{\Do}f_n(\nabla_v\langle v\rangle^{2s_1})^T
    \overline\alpha_n\nabla_v f_n\dd v\Big|\\
    \le&{}\frac14\int_{\Do}\langle v\rangle^{2s_1}
    (\nabla_v f_n)^T\overline\alpha_n\nabla_v f_n\dd v
    +C \|\langle v\rangle^{s_1}f_n\|_{L^2_v}^2
    \Big(1+\int_{\Do}\langle v\rangle^{2+\gamma}f_n^2\dd v\Big).
\end{align*}

The uniform $L^1_2$ bound gives
$|\overline b_n(f_n)|\lesssim\langle v\rangle^{1+\gamma}$ and
$|\overline c_n(f_n)|\lesssim\langle v\rangle^\gamma$. Thus the
terms containing $\overline b_n(f_n)$ and
$\overline c_n(f_n)$ on the right-hand side of \eqref{p-hard-weighted}
are bounded by, up to a constant,
$\int_{\Do}\langle v\rangle^{2s_1+\gamma}f_n^3\dd v$.
The correction $\lambda_n$  terms are bounded by
$\|\langle v\rangle^{s_1}f_n\|_{L^2}^2$, since
$|\nabla_v^j(\langle v\rangle^\gamma\lambda_n)|
\lesssim\langle v\rangle^{\gamma-j}$ for $j=1,2$.

By Hölder's inequality, Sobolev embedding, and the $L^2_v$ bound
from {\rm (i)}, we have 
\begin{align*}
    &\int_{\Do}\langle v\rangle^{2s_1+\gamma}f_n^3\dd v\\
    \lesssim &{}\|\langle v\rangle^{\gamma/4}f_n\|_{L^2}
    \|\langle v\rangle^{s_1}f_n\|_{L^2}^{1/2}
    \|\langle v\rangle^{s_1+\gamma/2}f_n\|_{L^6}^{3/2}\\
    \le&{} \frac14 \COE
    \|\nabla_v(\langle v\rangle^{s_1+\gamma/2}f_n)\|_{L^2}^2
    +C\|\langle v\rangle^{\gamma/2}f_n\|_{L^2_v}^2
    \|\langle v\rangle^{s_1}f_n\|_{L^2}^2,
\end{align*}
where we use
$\|\langle v\rangle^{\gamma/4}f_n\|_{L^2}^4
\le\|f_n\|_{L^2_v}^2\|\langle v\rangle^{\gamma/2}f_n\|_{L^2_v}^2$.
Combining these estimates with \eqref{p-hard-weighted}, we have 
\begin{equation}
\label{s-1}
\begin{aligned}
    &\frac{\dd}{\dd t}\|\langle v\rangle^{s_1}f_n\|_{L^2_v}^2
    +\COE
    \|\langle v\rangle^{s_1+\gamma/2}\nabla_v f_n\|_{L^2_v}^2
    \lesssim \|\langle v\rangle^{s_1}f_n\|_{L^2_v}^2
    \Big(1+\int_{\Do}\langle v\rangle^{2+\gamma}f_n^2\dd v\Big).
\end{aligned}
\end{equation}

We consider the weighted $L^1$-estimate.
Following the moment argument in \cite{DV00a}, we test the
approximation equation \eqref{app-1} by $\langle v\rangle^{2+s_2}$.
Using $\operatorname{tr}a_n(v-v_*)+b_n(v-v_*)\cdot(v-v_*)=0$, we obtain
\begin{equation*}
\begin{aligned}
 &\frac{\dd}{\dd t}\|\langle v\rangle^{2+s_2}f_n\|_{L^1_v}\\
    =&{}(2+s_2)\int_{\Do\times\Do}f_nf_{n*}^2
    \Big(
        \alpha\langle v\rangle^{s_2-2}v^Ta_n(v-v_*)v\\
    &+
        \big(\langle v\rangle^{s_2}-\langle v_*\rangle^{s_2}\big)
        b_n(v-v_*)\cdot v_*
    \Big)\dd v_*\dd v\\
    &+\int_{\Do}f_n\Big[
    (n^{-1}+\langle v\rangle^\gamma\lambda_n)
    \Delta_v\langle v\rangle^{2+s_2}
    +2\nabla_v(\langle v\rangle^\gamma\lambda_n)\cdot
    \nabla_v\langle v\rangle^{2+s_2}\Big]\dd v,
\end{aligned}
\end{equation*}
where, by definition, the $\lambda_n$ correction terms are bounded by 
$C\|\langle v\rangle^{2+s_2}f_n\|_{L^1}$.

To estimate the collision term on the right-hand side, we use the following identities
\begin{align*}
    v^Ta_n(v-v_*)v
    &=(|v-v_*|^2+n^{-2})^{\gamma/2}
    e^{-|v-v_*|^2/n^2}
    \bigl(|v|^2|v_*|^2-(v\cdot v_*)^2\bigr),\\
    b_n(v-v_*)\cdot v_*
    &=2(|v-v_*|^2+n^{-2})^{\gamma/2}
    e^{-|v-v_*|^2/n^2}\bigl(|v_*|^2-v\cdot v_*\bigr).
\end{align*}
On the region where $\langle v_*\rangle\ge K\langle v\rangle$ for some $K\ge 1$ large enough,
the collision integrand is bounded above by
\begin{align*}
   (2+s_2) f_nf_{n*}^2 e^{-|v-v_*|^2/n^2}
    \bigl(C\langle v\rangle^{s_2}\langle v_*\rangle^{2+\gamma}
    -C^{-1}\langle v_*\rangle^{2+s_2+\gamma}\bigr).
\end{align*}
We choose $K$ such that $CK^{-s_2}=(2C)^{-1}$.
On the domain $\{\langle v_*\rangle\ge K\langle v\rangle\}$, we have 
\begin{align*}
C\langle v\rangle^{s_2}\langle v_*\rangle^{2+\gamma}
    -C^{-1}\langle v_*\rangle^{2+s_2+\gamma}\le-  (2C)^{-1}\langle v_*\rangle^{2+s_2+\gamma}.
\end{align*}
On the remaining region, since $\langle v_*\rangle<K\langle v\rangle$
and $\gamma\le1$, the collision integrand is bounded above by
$C f_nf_{n*}^2\langle v\rangle^{2+s_2}\langle v_*\rangle^2$.

Since $\|\langle v\rangle^2 f_n\|_{L^1}$ is uniformly bounded,
we choose $L$ sufficiently large that $\int_{B^L_v}f_n\dd v\ge M_0/2$.
We restrict the negative contribution to
$(v,v_*)\in B^L_v\times B^{n/2}_{v_*}$ with
$\langle v_*\rangle\ge K\langle L\rangle$.
On this domain, we have
$e^{-|v-v_*|^2/n^2}\ge e^{-(L+1/2)^2}$.
The contribution from $\{\langle v_*\rangle<K\langle L\rangle\}$
to the weighted integral of $f_{n*}^2$ is bounded by $C\|f_n\|_{L^2}^2$.
For the tail, we use
\begin{align*}
    \int_{\{|v|>n/2\}}\langle v\rangle^{2+s_2+\gamma}f_n^2\dd v
    \le Cn^{-(2+s_2+\gamma)}
    \|\langle v\rangle^{2+s_2+\gamma}f_n\|_{L^2}^2.
\end{align*}
It follows that
\begin{equation}
    \label{s2}
\begin{aligned}
    &\frac{\dd}{\dd t}\|\langle v\rangle^{2+s_2}f_n\|_{L^1_v}
    +C^{-1}\int_{\Do}\langle v\rangle^{2+s_2+\gamma}f_n^2\dd v\\
    \lesssim&{} \|\langle v\rangle^{2+s_2}f_n\|_{L^1}
    \Big(1+\int_{\Do}\langle v\rangle^2f_n^2\dd v\Big)
    +\|f_n\|_{L^2}^2
    +n^{-(2+s_2+\gamma)}
    \|\langle v\rangle^{2+s_2+\gamma}f_n\|_{L^2}^2.
\end{aligned}
\end{equation}

We add \eqref{s2} and the weighted $L^2$-estimate \eqref{s-1}, with parameter
$s_0:=2+s_2+\gamma$, multiplied by $n^{-s_0}$. Then we have 
\begin{equation}
\label{s-3}
\begin{aligned}
    &\frac{\dd}{\dd t}\big( n^{-s_0}\|\langle v\rangle^{s_0}f_n\|_{L^2}^2+\|\langle v\rangle^{2+s_2}f_n\|_{L^1}\big)+C^{-1}\int_{\Do}\langle v\rangle^{s_0}f_n^2\dd v\\
    \lesssim &{} n^{-s_0}\|\langle v\rangle^{s_0}f_n\|_{L^2_v}^2
    \Big(1+\int_{\Do}\langle v\rangle^{2+\gamma}f_n^2\dd v\Big)\\
    &+ \|\langle v\rangle^{2+s_2}f_n\|_{L^1}
    \Big(1+\int_{\Do}\langle v\rangle^2f_n^2\dd v\Big)
    +1.
\end{aligned}
\end{equation}

By Hölder's inequality, we have
\begin{align*}
    \int_{\Do}\langle v\rangle^2f_n^2\dd v
    &\le
    \|\langle v\rangle^{s_0}f_n\|_{L^2_v}^{
        \frac{2(\gamma+s_2)}{2+s_2}}
    \Big(\int_{\Do}\langle v\rangle^{s_0}f_n^2\dd v
    \Big)^{\frac{2-\gamma}{2+s_2}},\\
    \int_{\Do}\langle v\rangle^{2+\gamma}f_n^2\dd v
    &\le
    \|\langle v\rangle^{s_0}f_n\|_{L^2_v}^{
        \frac{2s_2}{2+s_2}}
    \Big(\int_{\Do}\langle v\rangle^{s_0}f_n^2\dd v
    \Big)^{\frac{2}{2+s_2}},
\end{align*}
where we use
$\|\langle v\rangle^{\gamma/2}f_n\|_{L^2}
\le\|\langle v\rangle^{s_0}f_n\|_{L^2}$.

We add up \eqref{s-3} with \eqref{s-1}
with a given $s_1$ in Lemma \ref{lem:apri-hard}-{\rm (ii)}.
By Young's inequality, we have
\begin{align*}
    &\frac{\dd}{\dd t}
    \Big(
        \|\langle v\rangle^{s_1}f_n\|_{L^2}^2
        +\|\langle v\rangle^{2+s_2}f_n\|_{L^1}
        +n^{-s_0}
        \|\langle v\rangle^{s_0}f_n\|_{L^2}^2
    \Big)\\
    &\quad+\COE
    \|\langle v\rangle^{s_1+\gamma/2}\nabla_v f_n\|_{L^2}^2
    +C^{-1}\int_{\Do}\langle v\rangle^{s_0}f_n^2\dd v\\
    \lesssim&{}
    \Big(
        1+\|\langle v\rangle^{s_1}f_n\|_{L^2}^2
        +\|\langle v\rangle^{2+s_2}f_n\|_{L^1}
        +n^{-s_0}
        \|\langle v\rangle^{s_0}f_n\|_{L^2}^2
    \Big)^{2+2/s_2}.
\end{align*}
By the Gaussian cutoff in \eqref{f:n-0}, we have
\begin{align*}
    \sup_n n^{-s_0}
    \|\langle v\rangle^{s_0}f_{n,0}\|_{L^2}^2<\infty.
\end{align*}
By ODE comparison and integration in time, we obtain the uniform
bounds in {\rm (ii)} for $T>0$ sufficiently small.

\medskip

\noindent{\bf {\rm (iii)}. Uniform $L^p$-bounds.}

We multiply the
approximation equation \eqref{app-1} by $ f_n^{p-1}$ to derive
\begin{equation*}
\begin{aligned}
    \frac1p\frac{\dd}{\dd t}\int_{\Do}f_n^p\dd v
    ={}&-(p-1)\int_{\Do}f_n^{p-2}
    (\nabla_v f_n)^T\overline\alpha_n\nabla_v f_n\dd v\\
    &-\frac{p-1}{p+1}\int_{\Do}f_n^{p+1}
    \overline c_n(f_n)\dd v
    -\frac{p-1}{p}\int_{\Do}f_n^p\Delta_v\lambda_n\dd v\\
    =:&{}-A_n+B_n+C_n.
\end{aligned}
\end{equation*}

By using \eqref{coe:1}, we have
\begin{equation*}
    A_n\ge\frac{4(p-1)}{p^2}\COE
    \|\langle v\rangle^{\gamma/2}\nabla_v f_n^{\frac p2}\|_{L^2_v}^2.
\end{equation*}
By Hölder's and Gagliardo--Nirenberg inequalities give
\begin{align*}
    |B_n|
    &\lesssim \|\langle v\rangle^{\gamma}f_n\|_{L^2_v}\|f_n^{\frac p2}\|_{L^4_v}^2\\
    &\lesssim \|\langle v\rangle^{\gamma}f_n\|_{L^2_v}
    \|f_n^{\frac p2}\|_{L^2_v}^{1/2}
    \|\nabla_v f_n^{\frac p2}\|_{L^2_v}^{3/2}\\
    &\le \delta\|\nabla_v f_n^{\frac p2}\|_{L^2}^2
    +C\|\langle v\rangle^{\gamma}f_n\|_{L^2}^{4}\|f_n\|_{L^p}^p,
\end{align*}
where we used Young's inequality and the uniform weighted $L^2_v$
bound from  {\rm (ii)} in the last inequality.
Since $\|\Delta_v\lambda_n\|_{L^\infty}\lesssim n^{-2}$, we have
$|C_n|\lesssim n^{\gamma-2}\|f_n\|_{L^p}^p$ uniformly in $n$.
Then 
Grönwall's inequality and integration in time give {\rm (iii)}.

\medskip

\noindent{\bf {\rm (iv)}. Uniform weighted $H^1$-bounds.}

We take $s=2+\gamma$. Testing the approximation equation by
$-\nabla_v\cdot(\langle v\rangle^{2s}\nabla_v f_n)$ and integrating
by parts, we obtain
\begin{align*}
    &\frac12\frac{\dd}{\dd t}\|\langle v\rangle^s\nabla_v f_n\|_{L^2}^2
    +\sum_{i=1}^d\int_{\Do}\langle v\rangle^{2s}
    (\nabla_v\d_i f_n)^T\overline\alpha_n
    \nabla_v\d_i f_n\dd v\\
    =&{}\frac12\int_{\Do}
    \nabla_v\cdot\big(\overline\alpha_n
    \nabla_v\langle v\rangle^{2s}\big)|\nabla_v f_n|^2\dd v\\
    &+\frac12\sum_{i=1}^d\int_{\Do}
    (\nabla_v f_n)^T
    \d_i\big(\langle v\rangle^{2s}\d_i\overline\alpha_n\big)
    \nabla_v f_n\dd v\\
    &-\sum_{i=1}^d\int_{\Do}
    \d_i f_n\,(\nabla_v\langle v\rangle^{2s})^T
    (\d_i\overline\alpha_n)\nabla_v f_n\dd v\\
    &+\sum_{i=1}^d\int_{\Do}
    \nabla_v(\langle v\rangle^{2s}\d_i f_n)\cdot
    \d_i\big(f_n^2\bar b_n(f_n)
    +f_n\nabla_v(\langle v\rangle^\gamma\lambda_n)\big)\dd v.
\end{align*}
By the uniform coercivity bound \eqref{coe:1}, we have
\begin{align*}
    \sum_{i=1}^d\int_{\Do}\langle v\rangle^{2s}
    (\nabla_v\d_i f_n)^T\overline\alpha_n
    \nabla_v\d_i f_n\dd v
    \ge \COE 
    \|\langle v\rangle^{s+\gamma/2}\nabla_v^2 f_n\|_{L^2}^2.
\end{align*}

Using $|\nabla_v^j a_n(v-v_*)|
\lesssim\langle v-v_*\rangle^{2+\gamma-j}$ for $0\le j\le2$,
together with the derivative bounds on $\langle v\rangle^\gamma\lambda_n$,
we bound the first three terms on the right-hand side by
\begin{align*}
    C(1+\|f_n\|_{L^2}^2)
    \|\langle v\rangle^{s+\gamma/2}\nabla_v f_n\|_{L^2}^2
    +C\|\langle v\rangle^s\nabla_v f_n\|_{L^2}^2
    \int_{\Do}\langle v\rangle^{2+\gamma}f_{n}^2\dd v.
\end{align*}

For the last term, the $L^1_2$ bound gives
$|\bar b_n(f_n)|\lesssim\langle v\rangle^{1+\gamma}$ and
$|\nabla_v\bar b_n(f_n)|\lesssim\langle v\rangle^\gamma$.
By Hölder inequality, we have
\begin{align*}
    &\Big|\sum_{i=1}^d\int_{\Do}
    \nabla_v(\langle v\rangle^{2s}\d_i f_n)\cdot
    \d_i\big(f_n^2\bar b_n(f_n)
    +f_n\nabla_v(\langle v\rangle^\gamma\lambda_n)\big)
    \dd v\Big|\\
    &\quad\lesssim
    \big(\|\langle v\rangle^{s+\gamma/2}\nabla_v^2 f_n\|_{L^2}
    +\|\langle v\rangle^s f_n\|_{H^1}\big)
    \big(1+\|\langle v\rangle^s f_n\|_{L^\infty}\big)
    \|\langle v\rangle^s f_n\|_{H^1}.
\end{align*}
By using the Gagliardo--Nirenberg inequality, we have 
\begin{align}
\label{L-infty:Young}
    \|\langle v\rangle^s f_n\|_{L^\infty}
    \lesssim
    \|\langle v\rangle^s f_n\|_{H^1}^{1/2}
    \big(\|\langle v\rangle^{s+\gamma/2}\nabla_v^2 f_n\|_{L^2}
    +\|\langle v\rangle^s f_n\|_{H^1}\big)^{1/2}.
\end{align}
Hence, by Young's inequality, the last term is bounded by
\begin{align*}
    \delta\|\langle v\rangle^{s+\gamma/2}\nabla_v^2 f_n\|_{L^2}^2
    +C\big(1+\|\langle v\rangle^s f_n\|_{H^1}^6\big).
\end{align*}

Combining the above estimates, we have 
\begin{equation}
    \label{h-1}
\begin{aligned}
    &\frac{\dd}{\dd t}\|\langle v\rangle^s\nabla_v f_n\|_{L^2}^2
    +\COE 
    \|\langle v\rangle^{s+\gamma/2}\nabla_v^2 f_n\|_{L^2}^2\\
\lesssim &{} (1+\|f_n\|_{L^2}^2)
    \|\langle v\rangle^{s+\gamma/2}\nabla_v f_n\|_{L^2}^2
    +\|\langle v\rangle^s\nabla_v f_n\|_{L^2}^2
    \|\langle v\rangle^sf_n\|_{L^2}^2.
\end{aligned}
\end{equation}

To control $\|\langle v\rangle^{s+\gamma/2}\nabla_v f_n\|_{L^2}^2$,
we use the weighted $L^2$ identity from {\rm (ii)} with weight
$\langle v\rangle^{2s}$ to obtain
\begin{equation}
\label{l-2:s}
\begin{aligned}
    &\frac{\dd}{\dd t}\|\langle v\rangle^s f_n\|_{L^2}^2
    +\COE
    \|\langle v\rangle^{s+\gamma/2}\nabla_v f_n\|_{L^2}^2\\
    \lesssim&{}
    \|\langle v\rangle^s f_n\|_{L^2}^2
    \Big(1+\int_{\Do}\langle v\rangle^s f_n^2\dd v
    +\|\langle v\rangle^s f_n\|_{L^\infty}\Big),
\end{aligned}
\end{equation}
where we use the bound
$\langle v\rangle^\gamma f_n\le\|\langle v\rangle^s f_n\|_{L^\infty}$.

We multiply \eqref{l-2:s} by a sufficiently large constant $C$,
independent of $n$, and add it to \eqref{h-1}. By the uniform $L^2_v$
bound from {\rm (i)}, we can absorb the term containing
$\|\langle v\rangle^{s+\gamma/2}\nabla_v f_n\|_{L^2}^2$
on the right-hand side of \eqref{h-1}. We then use
\eqref{L-infty:Young} and Young's inequality to estimate the term
containing $\|\langle v\rangle^s f_n\|_{L^\infty}$ and absorb the
resulting second-order term. We obtain
\begin{equation*}
\begin{aligned}
    &\frac{\dd}{\dd t}\|\langle v\rangle^s f_n\|_{H^1}^2+\|\langle v\rangle^{s+\gamma/2}\nabla_v f_n\|_{H^1}^2\lesssim 1+\|\langle v\rangle^s f_n\|_{H^1}^6.
\end{aligned}
\end{equation*}
Then ODE comparison gives the uniform bounds in {\rm (iv)} for $0<T'\le T$
sufficiently small, independently of $n$.

\end{proof}

\subsection{Existence of weak solutions}\label{subsec-2:sol}

\begin{lemma}\label{lem:ext-hard}
Let $0<\gamma\le1$ and $s>\gamma$. Let $f_0\in L^1_2\cap L^2(\Do)$ be non-negative such that
\begin{align*}
    \langle v\rangle^{\gamma/2}f_0\in L^2_v\quad\text{and}\quad
    \langle v\rangle^{2+s}f_0\in L^1_v.
\end{align*}
Then, for $T>0$ sufficiently small, there exists a weak solution $f$ of the WK Landau
equation \eqref{landau} with initial datum $f_0$ on $[0,T]$. We have
\begin{gather*}
    \langle v\rangle^{\gamma/2}f\in L^\infty_tL^2_v,
    \qquad
    \langle v\rangle^\gamma\nabla_v f\in L^2_tL^2_v,\\
    \langle v\rangle^{2+s}f\in L^\infty_tL^1_v,
    \qquad
    \langle v\rangle^{2+\gamma+s}f^2\in L^1_tL^1_v.
\end{gather*}
Moreover, for every $t\in[0,T]$, we have conservation of mass,
momentum and energy
\begin{align*}
    \int_{\Do}(1,v,|v|^2)f(t,v)\dd v
    =\int_{\Do}(1,v,|v|^2)f_0(v)\dd v.
\end{align*}

If in addition $\langle v\rangle^{2+\gamma}f_0\in H^1_v$,
then there exists $0<T'\le T$ such that
$f\in L^\infty([0,T'];H^1(\Do))\cap L^2([0,T'];H^2(\Do))$.
If $\langle v\rangle^{s_1}f_0\in L^2(\Do)$ and
$\langle v\rangle^{2+s_2}f_0\in L^1(\Do)$ for some
$s_1\ge\gamma/2$ and $s_2>\gamma$, then
there exists $0<T'\le T$ such that 
\begin{gather*}
    f\in L^\infty([0,T'];L^2_{s_1}\cap L^1_{2+s_2}(\Do))
    \cap L^2([0,T'];L^2_{1+s_2/2+\gamma/2}(\Do))\\
    \text{and}\quad \nabla_v f\in L^2([0,T'];L^2_{s_1+\gamma/2}(\Do)).
\end{gather*}
\end{lemma}

\begin{proof}
We obtain the existence result by repeating the argument for the Maxwellian case in Section~\ref{subsec-1:sol}. We only sketch the proof here.
We choose $T>0$ so that the estimates in
Lemma~\ref{lem:apri-hard}-{\rm (i)} and {\rm (ii)} hold on $[0,T]$.
For each fixed $n$, the regularised kernel is bounded and
$f_{n,0}\in L^6_v$. The $L^6_v$ estimate for the approximate equation
and the continuation argument in Section~\ref{subsec-1:sol} then allow
us to extend $f_n$ to $[0,T]$.
We pass to the limit in the weak formulation using the uniform higher moment bounds on $f_n$ and $f_n^2$.
Finally, we pass to the limit in the moment identities \eqref{cl:energy-app}.
The uniform $(2+s)$-moment bound controls the energy tails
and gives conservation of energy.

The additional regularity follows by passing to the limit
in the uniform bounds of Lemma~\ref{lem:apri-hard}-{\rm (ii)} and {\rm (iv)}
on $[0,T']$.
\end{proof}

\subsection{Uniqueness and stability}
\label{subsec-2:sta}

\begin{lemma}
Let $f_1$ and $f_2$ be two solutions on $[0,T]$ constructed as in
Lemma~\ref{lem:ext-hard}. 
We assume in addition that, for $i=1,2$,
\begin{equation}
    \label{unique:i}
    f_i\in L^\infty([0,T];H^1(\Do))\cap L^2([0,T];H^2(\Do))\quad\text{and}\quad \langle v\rangle^{12+2\gamma}f_i\in L^\infty_tL^2_v.
\end{equation}

Then, for almost every $t\in[0,T]$, we have
\begin{align*}
    \|f_1(t)-f_2(t)\|_{L^2_v}
    &\le C\|f_1(0)-f_2(0)\|_{L^2_v}^{\frac12}\\
    &\quad\times
    \exp\Big(C\int_0^t
    \big(1+\|\nabla_v f_2(s)\|_{L^2_{6+\gamma}}^2\big)
    \dd s\Big),
\end{align*}
where $C$ depends only on the uniform bounds in the statement and
the lower bound on the coercivity constant.
In particular, if $f_1(0)=f_2(0)$, then $f_1=f_2$ almost everywhere
on $[0,T]\times\Do$.
\end{lemma}

\begin{remark}
We note that, for solutions with the same conserved mass, we also
obtain stability in the Wasserstein distance $W_2$, since
\begin{align*}
    W_2^2(f_1,f_2)
    &\le 2\int_{\Do}|v|^2|f_1-f_2|\dd v\\
    &\le 2\|\langle v\rangle^{-2}\|_{L^2_v}
    \|f_1-f_2\|_{L^2_4}.
\end{align*}
Since $\langle v\rangle^{-2}\in L^2(\Do)$, the preceding
$L^2_4$ stability estimate \eqref{sta:L2-4} gives the desired conclusion.

For the classical Landau equation, \textcite{FG17} 
showed the stability in the Wasserstein distance $W_2$.
\end{remark}

\begin{proof}
By \eqref{unique:i}, the Sobolev embedding
$H^1(\R^3)\hookrightarrow L^6(\R^3)$, and the assumption
$\langle v\rangle^{12+2\gamma}f_i\in L^\infty_tL^2_v$, we have
\begin{align*}
    \|\langle v\rangle^{(5+\gamma)/2}f_i\|_{L^4}
    \le \|\langle v\rangle^{10+2\gamma}f_i\|_{L^2}^{1/4}
    \|f_i\|_{L^6}^{3/4}.
\end{align*}
Then we have $\langle v\rangle^{5+\gamma/2}f_i\in L^\infty_tL^4_v$.
Moreover, integrating by parts with weight $\langle v\rangle^{12+2\gamma}$,
we obtain
\begin{align*}
    \|\langle v\rangle^{6+\gamma}\nabla_v f_i\|_{L^2}^2
    &\le \|\langle v\rangle^{12+2\gamma}f_i\|_{L^2}
    \|\Delta_v f_i\|_{L^2}
    +C\|\langle v\rangle^{5+\gamma}f_i\|_{L^2}^2,
\end{align*}
since $\langle v\rangle^{6+\gamma}\nabla_v f_i\in L^2_tL^2_v$.

Let $\bar f=f_1-f_2$. Then $\bar f$ satisfies
$\bar f|_{t=0}=\bar f_0$ and
\begin{equation*}
\begin{aligned}
    \d_t\bar f
    ={}&\nabla_v\cdot\big(
    \bar a(f_1^2)\nabla_v\bar f
    +\bar a(f_1^2-f_2^2)\nabla_v f_2\big)\\
    &-\nabla_v\cdot\big(
    \bar b(f_1)(f_1+f_2)\bar f
    +\bar b(\bar f)f_2^2\big).
\end{aligned}
\end{equation*}

We test the difference equation by $\langle v\rangle^8\bar f$.
Indeed, by the preceding bounds and the kernel bounds, each flux
multiplied by $\langle v\rangle^4$ belongs to $L^2_tL^2_v$.
Hence, we have  $\langle v\rangle^4\bar f\in L^2_tH^1_v$ and
$\d_t(\langle v\rangle^4\bar f)\in L^2_tH^{-1}_v$, which justifies
the test. We repeatedly use
\begin{equation}
\label{useful}
    |\nabla_v(\langle v\rangle^8\bar f)|
    \le \langle v\rangle^4
    \big(|\nabla_v(\langle v\rangle^4\bar f)|
    +4\langle v\rangle^4|\bar f|\big).
\end{equation}

\begin{itemize}
    \item \underline{\it The principal diffusion term.}
By symmetry of $\bar a(f_1^2)$, we have
\begin{align*}
    &\int_{\Do}\nabla_v(\langle v\rangle^8\bar f)\cdot
    \bar a(f_1^2)\nabla_v\bar f\dd v\\
    =&{}\int_{\Do}
    \big(\nabla_v(\langle v\rangle^4\bar f)\big)^T
    \bar a(f_1^2)\nabla_v(\langle v\rangle^4\bar f)\dd v\\
    &-\int_{\Do}\bar f^2
    \big(\nabla_v\langle v\rangle^4\big)^T
    \bar a(f_1^2)\nabla_v\langle v\rangle^4\dd v\\
    \ge&{}\COE\|\nabla_v(\langle v\rangle^4\bar f)\|_{L^2}^2
    -C\|\langle v\rangle^4\bar f\|_{L^2}^2.
\end{align*}
Here we use the common positive lower coercivity bound. For the last
integral, the radial kernel identity gives
\begin{align*}
    v^T\bar a(f_1^2)v
    &\lesssim \langle v\rangle^{2+\gamma}
    \int_{\Do}\langle v_*\rangle^{2+\gamma}f_{1*}^2\dd v_*.
\end{align*}
Since $\nabla_v\langle v\rangle^4=4\langle v\rangle^2v$ and
$6+\gamma\le8$, the stated bound follows.

    \item \underline{\it The $\bar a(f_1^2-f_2^2)$ term.}
We note that
\begin{align*}
    |\bar a(f_1^2-f_2^2)(v)|
    \lesssim\langle v\rangle^{2+\gamma}\|\bar f\|_{L^2}
    \|\langle v\rangle^{2+\gamma}(f_1+f_2)\|_{L^2}.
\end{align*}
By \eqref{useful} and Young's inequality, we have
\begin{align*}
    &\Big|\int_{\Do}\nabla_v(\langle v\rangle^8\bar f)
    \cdot\bar a(f_1^2-f_2^2)\nabla_v f_2\dd v\Big|\\
    \le&{}\delta\|\nabla_v(\langle v\rangle^4\bar f)\|_{L^2}^2
    +C_\delta\bigl(1+\|\langle v\rangle^{6+\gamma}
    \nabla_v f_2\|_{L^2}^2\bigr)
    \|\langle v\rangle^4\bar f\|_{L^2}^2.
\end{align*}

    \item \underline{\it The $\bar b(f_1)$ term.}
Since $|\bar b(f_1)|\lesssim\langle v\rangle^{1+\gamma}$, we have
\begin{align*}
    \|\langle v\rangle^4\bar b(f_1)(f_1+f_2)\bar f\|_{L^2}
    &\lesssim \|\langle v\rangle^{1+\gamma}(f_1+f_2)\|_{L^4}
    \|\langle v\rangle^4\bar f\|_{L^4}.
\end{align*}
The first factor is uniformly bounded since
$1+\gamma\le(5+\gamma)/2$. By \eqref{useful}, the
Gagliardo--Nirenberg inequality, and Young's inequality, we obtain
\begin{align*}
    &\Big|\int_{\Do}\nabla_v(\langle v\rangle^8\bar f)\cdot
    \bar b(f_1)(f_1+f_2)\bar f\dd v\Big|\\
    \le&{}\delta\|\nabla_v(\langle v\rangle^4\bar f)\|_{L^2}^2
    +C_\delta\|\langle v\rangle^4\bar f\|_{L^2}^2.
\end{align*}

    \item \underline{\it The $\bar b(\bar f)$ term.}
We note that
\begin{align*}
    |\bar b(\bar f)(v)|
    \lesssim\langle v\rangle^{1+\gamma}
    \|\langle v\rangle^{1+\gamma}\bar f\|_{L^1}.
\end{align*}
By Hölder's inequality, we have
\begin{align*}
    \|\langle v\rangle^{1+\gamma}\bar f\|_{L^1}
    &\le \|\langle v\rangle^{\gamma-3}\|_{L^2}
    \|\langle v\rangle^4\bar f\|_{L^2}\lesssim  \|\langle v\rangle^4\bar f\|_{L^2}.
\end{align*}
Hence, we have 
\begin{align*}
    \|\langle v\rangle^4\bar b(\bar f)f_2^2\|_{L^2}
    &\lesssim \|\langle v\rangle^4\bar f\|_{L^2}
    \|\langle v\rangle^{(5+\gamma)/2}f_2\|_{L^4}^2
    \lesssim \|\langle v\rangle^4\bar f\|_{L^2}.
\end{align*}
By \eqref{useful} and Young's inequality, we have 
\begin{align*}
    &\Big|\int_{\Do}\nabla_v(\langle v\rangle^8\bar f)\cdot
    \bar b(\bar f)f_2^2\dd v\Big|\\
    \le&{}\delta\|\nabla_v(\langle v\rangle^4\bar f)\|_{L^2}^2
    +C_\delta\|\langle v\rangle^4\bar f\|_{L^2}^2.
\end{align*}
\end{itemize}

We combine the above estimates and choose $\delta>0$ sufficiently small.
Then we have 
\begin{align}
\label{sta:L2-4} 
    \frac{\dd}{\dd t}\|\langle v\rangle^4\bar f\|_{L^2}^2
    \le C\bigl(1+\|\langle v\rangle^{6+\gamma}
    \nabla_v f_2\|_{L^2}^2\bigr)
    \|\langle v\rangle^4\bar f\|_{L^2}^2.
\end{align}
By Grönwall's inequality, we have
\begin{align*}
    \|\bar f\|_{L^\infty_tL^2_4}
    \le C\|\bar f_0\|_{L^2_4}.
\end{align*}
Finally, by interpolation, we have 
\begin{align*}
    \|\bar f\|_{L^\infty_tL^2_v}
    &\le C\|\bar f_0\|_{L^2_4}
    \le C\|\bar f_0\|_{L^2_v}^{1/2}
    \|\bar f_0\|_{L^2_8}^{1/2}
    \le C\|\bar f_0\|_{L^2_v}^{1/2}.
\end{align*}

\end{proof}

\appendix

\section{From the Hartree equation to the WK Landau equation}
\label{app}

In this appendix, we formally derive the WK Landau equation with
$\gamma=-3$ from the Hartree equation. We combine the four-wave kinetic
description in \cite{SN20} and \cite{DH23} with the small-angle argument
in \cite{DH26}.

We consider the Hartree equation on the torus
$\mathbb{T}_L^3=(\mathbb{R}/L\mathbb{Z})^3$, given by
\begin{equation*}
    i\partial_t u+\Delta u
    =\alpha\bigl(W*|u|^2\bigr)u,
    \qquad x\in\mathbb{T}_L^3,
\end{equation*}
where $\alpha>0$ is the coupling strength and the interaction kernel $W$
satisfies
\begin{equation*}
    |\widehat W(r)|^2\sim r^{-2-\nu},\quad \nu\in(0,2).
\end{equation*}
The gravitational Hartree multiplier in \cite{SN20} corresponds to the endpoint $\nu=2$ at small momentum transfer. For $0<\nu<2$ we use a power-law normalisation. At the endpoint we use a logarithmic normalisation, following the particle grazing limit in \cite{AV04}.
We treat the less singular
kernels first and explain in Remark \ref{rmk:gra} how to obtain the same
Coulomb WK Landau equation from the gravitational Hartree equation.

We use the normalised measure $L^{-3}\,\dd x$ for both convolution and
the Fourier transform. With $\Lambda_L=(2\pi/L)\mathbb{Z}^3$, our
Fourier convention is
\begin{align*}
    \widehat u(t,k)
    =\frac{1}{L^3}\int_{\mathbb{T}_L^3}
      u(t,x)e^{-ik\cdot x}\,\dd x,
    \qquad
    u(t,x)=\sum_{k\in\Lambda_L}\widehat u(t,k)e^{ik\cdot x}.
\end{align*}

Taking the Fourier transform of the Hartree equation gives
\begin{equation*}
    i\partial_t \widehat u(t,k)
    = |k|^2\widehat u(t,k)
    + \alpha
      \sum_{\substack{k_1,k_2,k_3\in\Lambda_L\\
                      k+k_2=k_1+k_3}}
      \widehat W(k_1-k_2)\,
      \widehat u(t,k_1)\overline{\widehat u(t,k_2)}
      \widehat u(t,k_3).
\end{equation*}
Here, $q=k_1-k_2=k-k_3$ denotes the momentum transfer.

To remove the linear oscillations, we define
\begin{align*}
    a_k(t)=e^{it|k|^2}\widehat u(t,k).
\end{align*}
The Fourier amplitudes then satisfy the following system of ODEs
\begin{align*}
    i\partial_t a_k(t)
    &=\alpha
      \sum_{\substack{k_1,k_2,k_3\in\Lambda_L\\
                      k+k_2=k_1+k_3}}
      e^{it\Omega}\,\widehat W(k_1-k_2)\,
      a_{k_1}(t)\overline{a_{k_2}(t)}a_{k_3}(t),\\
    \Omega
    &:=|k|^2+|k_2|^2-|k_1|^2-|k_3|^2.
\end{align*}
Resonant interactions occur precisely when
$\Omega=0$.

More precisely, we choose a radial Hartree multiplier whose squared
modulus has the following power-law singularity at the origin:
\begin{equation}
\label{W}
    |\widehat W(r)|^2
    =c_\nu r^{-2-\nu}\mathbb{1}_{\{r<1\}},\qquad r>0.
\end{equation}
For $\varepsilon\in(0,1)$, we define
\begin{equation}
\label{W-eps}
    \widehat W_\varepsilon(r)
    =\varepsilon^{-2}\widehat W(r/\varepsilon).
\end{equation}
The corresponding squared multiplier is
\begin{equation*}
    |\widehat W_\varepsilon(r)|^2
    =c_\nu\varepsilon^{\nu-2}r^{-2-\nu}
      \mathbb{1}_{\{r<\varepsilon\}},\qquad r>0.
\end{equation*}
This scaling preserves the radial moment
\begin{equation}
\label{moments-varepsilon}
    \int_0^\infty r^3|\widehat W_\varepsilon(r)|^2\,\dd r
    =\int_0^\infty r^3|\widehat W(r)|^2\,\dd r
    =\frac{c_\nu}{2-\nu}=:C_0.
\end{equation}

For the simultaneous limit, we take $\varepsilon=\varepsilon(L)$ such
that 
\begin{align}
\label{eps-L}
\varepsilon(L)\to0\quad \text{and}\quad L\varepsilon(L)\to\infty    
\end{align} as $L\to\infty$.
By \eqref{W-eps}, only momentum transfers $|q|<\varepsilon(L)$ contribute.
The second condition in \eqref{eps-L} ensures that the lattice spacing $2\pi/L$ is small
compared to $\varepsilon(L)$.

For each fixed relative speed, our scaling preserves the second angular
moment in the grazing limit, as in \cite{DH26}. To see this, we fix
$g=|k-k_2|>0$ and define the deviation angle $\theta$ by
\begin{align*}
    \cos\theta
    =\frac{(k-k_2)\cdot(k_3-k_1)}
           {|k-k_2|\,|k_3-k_1|}.
\end{align*}
On the resonant manifold, the momentum transfer satisfies
\begin{align*}
    |k_1-k_2|=g\sin(\theta/2).
\end{align*}
By \eqref{W-eps}, we have
\begin{align*}
    \bigl|\widehat W_\varepsilon
      \bigl(g\sin(\theta/2)\bigr)\bigr|^2
    =c_\nu\varepsilon^{\nu-2}g^{-2-\nu}
      \sin^{-2-\nu}(\theta/2)\,
      \mathbb{1}_{\{g\sin(\theta/2)<\varepsilon\}},
    \quad 0<\theta\le\pi.
\end{align*}
For each fixed $g>0$, the support shrinks to $\theta=0$ as
$\varepsilon\to0$. Since $\theta^2\sim 2(1-\cos\theta)$ as
$\theta\to0$, the change of variables $r=g\sin(\theta/2)$ gives
\begin{align*}
    &\int_0^\pi \theta^2\sin\theta\,
      \bigl|\widehat W_\varepsilon
      \bigl(g\sin(\theta/2)\bigr)\bigr|^2\,\dd\theta \\
   \sim&{}
      2\int_0^\pi (1-\cos\theta)\sin\theta\,
      \bigl|\widehat W_\varepsilon
      \bigl(g\sin(\theta/2)\bigr)\bigr|^2\,\dd\theta
      =\frac{16}{g^4}\int_0^g
      r^3|\widehat W_\varepsilon(r)|^2\,\dd r.
\end{align*}
For each fixed $g>0$, the second angular moment converges to $16C_0g^{-4}$
as $\varepsilon\to0$.

We now consider the formal kinetic and grazing limits. We take
$\alpha=L^{-1}$ and $t=\tau/(2\alpha^2)$. Following the continuum
kinetic description in \cite{SN20}, we let $n(\tau,k)$ denote the
spectral density associated with $\mathbb E|a_k(t)|^2$.

For fixed $\varepsilon>0$, the formal kinetic equation is
\begin{equation*}
    \label{eq:n-delta}
\begin{aligned}
    \partial_\tau n(\tau,k)
    ={}& C\int_{\R^9}|T_\varepsilon|^2
    \bigl[n_1n_3(n+n_2)-nn_2(n_1+n_3)\bigr]\delta(\Omega) \\
    &\quad\times
    \delta(k+k_2-k_1-k_3)
    \,\dd k_1\,\dd k_2\,\dd k_3,
\end{aligned}
\end{equation*}
where $n=n(\tau,k)$ and $n_j=n(\tau,k_j)$. By symmetry in $k_1$ and
$k_3$, the interaction coefficient can be written as
\begin{align*}
    T_\varepsilon
    =\frac12\bigl(\widehat W_\varepsilon(k_1-k_2)
                 +\widehat W_\varepsilon(k_3-k_2)\bigr).
\end{align*}
In the continuum description, the factor $\delta(\Omega)$ arises from
the distributional limit
\begin{align*}
    \frac{1}{t}\left|\int_0^t e^{is\Omega}\,\dd s\right|^2
    \rightharpoonup 2\pi\delta(\Omega)
    \qquad\text{as }t\to\infty,
\end{align*}
with $2\pi$ absorbed into $C$. Thus, the collision integral is supported
on the energy resonance manifold $\Omega=0$.

Parameterising the energy resonance manifold, we have
\begin{align}
\label{para-eq}
    \partial_\tau n(\tau,k)
    ={}& C\int_{\R^3\times \hS^2}|k-k_2|\,|T_\varepsilon|^2
    \big(n_1n_3(n+n_2)-nn_2(n_1+n_3)\big)
    \,\dd k_2\,\dd\sigma,
\end{align}
where $n_1=n(\tau,k_1)$ and $n_3=n(\tau,k_3)$, with
\begin{align*}
    k_1=\frac{k+k_2}{2}+\frac{|k-k_2|}{2}\sigma,
    \qquad
    k_3=\frac{k+k_2}{2}-\frac{|k-k_2|}{2}\sigma,
    \qquad \sigma\in\hS^2.
\end{align*}
Let $z=k-k_2$, so that $g=|z|$. By collision symmetry, the weak form of
\eqref{para-eq} is, up to a constant,
\begin{align*}
    \frac{\dd}{\dd\tau}\int_{\R^3}n\phi\,\dd k
    ={}& C\int_{\R^6\times\hS^2}g|T_\varepsilon|^2
    \bigl(nn_2(n_1+n_3)-n_1n_3(n+n_2)\bigr)
    \overline{\nabla}\phi\,\dd k\,\dd k_2\,\dd\sigma,
\end{align*}
where $\overline{\nabla}\phi=\phi_1+\phi_3-\phi-\phi_2$.
By symmetry in $k_1$ and $k_3$, we restrict to
$0\le\theta\le\pi/2$, absorbing the factor into $C$. On this hemisphere, $\dd\sigma=\sin\theta\,\dd\theta\,\dd p$
and $k_3\to k$ as $\theta\to0$, where $p$ parametrises the unit circle $\hS^1_{z^\perp}$.

To take the grazing limit, we use the angular expansion in 
\cite[Lemma~3.1]{DH26}. For fixed $z\ne0$ and smooth $\xi$, $\zeta$ and $\phi$, the expansion takes the form
\begin{equation}
    \label{limit}
    \begin{aligned}
    &\lim_{\theta\to0}\frac{1}{\theta^2}
    \int_{\mathbb{S}^1_{z^\perp}}
    \xi_3\zeta_1\overline{\nabla}\phi\dd p
  \\
   =&{}\frac{|\mathbb S^1|}{16}\Big[
    2|z|^2(\nabla_k-\nabla_{k_2})(\xi\zeta_2)\cdot
    \Pi_{z^\perp}(\nabla_k\phi-\nabla_{k_2}\phi_2)
    \\
    &\quad 
    +\xi\zeta_2(\nabla_k-\nabla_{k_2})\cdot
    \bigl(|z|^2\Pi_{z^\perp}
    (\nabla_k\phi-\nabla_{k_2}\phi_2)\bigr)
    \Big].
\end{aligned}
\end{equation}

We apply \eqref{limit} to the weak formulation to obvtain
\begin{align*}
    &\lim_{\theta\to0}\frac{1}{\theta^2}
    \int_{\hS^1_{(k-k_2)^\perp}}
    \bigl(nn_2(n_1+n_3)-n_1n_3(n+n_2)\bigr)
    \overline{\nabla}\phi\,\dd p\\
    =&{}-\frac{|\mathbb S^1|}{8}\,g^2
    \bigl(n_2^2\nabla_k n-n^2\nabla_{k_2}n_2\bigr)\cdot
    \Pi_{(k-k_2)^\perp}
    \bigl(\nabla_k\phi-\nabla_{k_2}\phi_2\bigr).
\end{align*}
For fixed $g>0$ and $\varepsilon<g/\sqrt{2}$, only the $\widehat W_\varepsilon(k_1-k_2)$ term contributes on this hemisphere. Hence, by the radial moment identity \eqref{moments-varepsilon}, we have 
\begin{align*}
    \int_0^{\pi/2}|T_\varepsilon|^2g^3\theta^2\sin\theta\,\dd\theta
    \to \frac{4C_0}{g}\quad\text{as $\varepsilon\to0$}.
\end{align*}
We thus formally obtain the weak form of the Coulomb WK Landau equation
\begin{align*}
    \frac{\dd}{\dd\tau}\int_{\R^3}n\phi\dd k
    ={}&-C\int_{\R^6}g^{-1}
    \bigl(n_2^2\nabla_k n-n^2\nabla_{k_2}n_2\bigr)\cdot
    \Pi_{(k-k_2)^\perp}
    \bigl(\nabla_k\phi-\nabla_{k_2}\phi_2\bigr)
    \dd k\dd k_2.
\end{align*}

\begin{remark}
\label{rmk:gra}
    We can also start from the gravitational Hartree equation considered
   in \cite{SN20}. The multiplier $\widehat W$
    corresponds to $\nu=2$ in \eqref{W} at the origin.
    \cite{LPT18} derived the Coulomb WK
    Landau collision operator from the Schrödinger--Poisson system
    in the leading logarithmic approximation.
    Here, we start from the screened model in
    \cite{SN20}, which gives a factor
    $(r^2+\varepsilon)^{-1}$ for each momentum transfer, where
    $\varepsilon$ denotes their Helmholtz parameter.
    We take the screened multiplier
    \begin{align*}
        |\widehat W_\varepsilon(r)|^2=(r^2+\varepsilon)^{-2}.
    \end{align*}
    For each fixed $R>0$, we have
    \begin{align*}
        \int_0^R r^3|\widehat W_\varepsilon(r)|^2\,\dd r
        &=\frac12\Big(\log(1+R^2/\varepsilon)
        -\frac{R^2}{\varepsilon+R^2}\Big)
        \sim\frac12 \log\varepsilon^{-1}.
    \end{align*}
   The logarithm comes from the range
    $\sqrt{\varepsilon}\le r\le R$, where the radial integrand is
    asymptotic to $1/r$. The same divergence appears in the particle
    momentum-transfer cross section in \cite{AV04}. We apply the normalisation of
    \cite{AV04} to the four-wave collision integral
    in \cite{SN20}. Thus, for each fixed $R>0$, we obtain
    \begin{align*}
        \frac{1}{\log\varepsilon^{-1}}
        \int_0^R r^3|\widehat W_\varepsilon(r)|^2\dd r
        \to \frac12
        \quad\text{as }\varepsilon\to0.
    \end{align*}
    We therefore replace $\widehat W_\varepsilon(r)$ by
$\widehat W_\varepsilon(r)/\sqrt{\log(1/\varepsilon)}$.
Repeating the small-angle argument with this normalisation, we formally
obtain the Coulomb WK Landau equation from the gravitational Hartree
equation.
\end{remark}

\printbibliography

\end{document}